\documentclass[a4paper,11pt]{article}
\usepackage[utf8]{inputenc}
\usepackage{titlesec}
\usepackage{gensymb}
\usepackage[x11names]{xcolor}
\usepackage{amsmath, amsfonts, amssymb}
\usepackage{textcomp}
\usepackage{setspace}
\usepackage{color}
\usepackage{minitoc}
\usepackage{graphicx}
\usepackage{amsthm}
\usepackage{thmtools}
\usepackage{thmbox}
\usepackage{xspace}
\usepackage{stmaryrd}
\usepackage{mdwlist}
\usepackage{dsfont}
\usepackage{pifont}
\usepackage{cancel}
\usepackage{mathrsfs}
\usepackage[left=2.7cm,right=2.7cm,top=2.5cm,bottom=2.5cm]{geometry}
\usepackage{lipsum}
\usepackage{enumerate}
\usepackage[colorlinks=true, allcolors=RoyalBlue2]{hyperref}

\newcommand \ds{\displaystyle}
\newcommand \ges{\geqslant}
\newcommand \les{\leqslant}
\newcommand{\N}{\mathbb{N}}

\newcommand{\R}{\mathbb{R}}
\newcommand{\C}{\mathbb{C}}

\newcommand{\Z}{\mathbb{Z}}
\newcommand{\dd}{\mathop{}\mathopen{}\mathrm{d}}

\newtheorem{theo}{Theorem}[section]

\newtheorem{pro}[theo]{Proposition}
\newtheorem{lem}[theo]{Lemma}
\newtheorem{cor}[theo]{Corollary}
\newtheorem{rq}[theo]{Remark}

\newenvironment{dem}
{\textbf{Proof:}
\normalfont}

\newcommand{\monhfill}{
    \parfillskip=0pt
    \widowpenalty=10000
    \displaywidowpenalty=10000
    \finalhyphendemerits=0
    \unskip\nobreak\null\hfil\penalty50
    \hskip2em\null\hfill
  }
  \newcommand{\symboleqed}{\ensuremath{\square}}
  \renewcommand{\qed}{\monhfill\symboleqed\par}

\title{STUDY OF AN ASYMPTOTIC MODEL FOR WATER-WAVES EQUATIONS}

\author{MARISSAËL Alexis \\ {\footnotesize Institut de Recherche Mathématique Avancée, Université de Strasbourg, France.}}

\date{December 16th, 2026}

\begin{document}
\maketitle

{\small
\noindent \textbf{Abstract}. We introduce a new asymptotic unidirectional model of the water-waves equations in the long-wave regime. We derive it, study the local and global well-posedness of its Cauchy problem, and prove the existence, positivity, regularity and exponential decay of solitons with speeds greater than 1.\\
\vspace{-0.2cm}

}

\normalsize

\section{Introduction}

\subsection{Motivations and results}
\ \ \ \ %The water-wave equations are crucial in fluid mechanics to understand many physical processes across the universe. 
The water-wave equations govern the motion of an inviscid, incompressible and irrotational fluid, and are among the fundamental models of fluid mechanics. However, their study is challenging and several asymptotic models have been introduced to better understand these equations. In this paper, we focus on the long-wave regime (shallow-water) and study a new unidirectional asymptotic model for the water-wave equations. Well-studied models in this regime are notably the Korteweg-de Vries and the Benjamin-Bona-Mahony equations. Our equation is a modification of these models with the introduction of a nonlocal dispersive term $\sqrt{\textup{id}-\partial_x^2}$. More precisely, in low frequencies, the symbol of the associated linear operator is of the same kind as that of the Korteweg-de Vries equation. It approximates one-dimensional long-wavelength surface water waves. In high frequencies, it behaves as a Schrödinger equation. This model is therefore particularly interesting, since it is probably the first one with such a mixed behaviour, associating two of the most studied dispersive equations.

The derivation of our model under the long-wave regime is similar to that of the Korteweg-de Vries equation, first introduced by Boussinesq in \cite{boussinesq1877}. It is known that the water-waves equations are consistent with the classical Boussinesq system at order 2 in the shallowness parameter, as reported for instance by Lannes in \cite[section 5.1.3]{lannes2013}. For our equation, the derivation can be made in the same way as for the Korteweg-de Vries equation. We choose the parameters appropriately to make the asymptotic expansion work and we prove that this Boussinesq system is consistent at order 1 with our equation, so by transitivity, the water-waves equations are consistent at order 1 with our equation.

We are also interested in proving the well-posedness of the Cauchy problem associated with our equation. Many works have been carried out to prove the existence of a unique local solution of the Korteweg-de Vries equation, notably by Craig in \cite{craig1985} (with a short time of existence) and by Schneider and Wayne in \cite{schneider2000} (with a time scale of order the inverse of the non-linear parameter). Concerning the Benjamin-Bona-Mahony equation, Bona and Tzvetkov proved in \cite{bona2009} the existence of a unique global solution for an initial datum in $H^s$, with $s\ges 0$. In our case, we prove that there is a unique local solution with a time scale of order the inverse of the nonlinearity parameter. This requires a low regularity on the initial datum. We can even go further and ask for less regularity if we do not require the existence time to be independent on the parameters. Next, we draw inspiration from the study of the non-linear Schrödinger equation, for which Ginibre and Velo proved the existence of a unique global solution in \cite{ginibre1980}, and which is reported for instance in \cite{linares2015}. For our equation, we prove the existence of a local solution by the Banach fixed-point theorem, which requires some dispersive estimates of Strichartz-type, obtained in \cite{melinand2024}.

Finally, the question of the existence of solitons is natural for our equation since the Korteweg-de Vries and the non-linear Schrödinger equations admit solitons. It was proved by Korteweg and de Vries in \cite{korteweg1895} for the first one, and by Berestycki and Lions in \cite{berestycki1983} for the second one. The existence of solitons for other asymptotic models in the shallow water regime has been studied recently. For instance, Ehrström, Groves and Wahlén proved the existence of solitons of the Whitham equation in \cite{ehrström2012}. For our equation, we will focus on the free-parameter version. To prove the existence of such solutions with constant speed and shape, it is important to note that our equation is Hamiltonian. But solving the minimisation problem naturally associated turns out to be hard: excluding dichotomy when using the concentration-compactness theorem from \cite{lions1984} is problematic. We rather use a different approach, introduced in \cite{chen2011} for an abcd-Boussinesq system, which consists in considering a modified quadratic Hamiltonian in the minimisation problem. It allows us to prove the existence of solitons with speeds greater than 1. Positivity then follows from explicit integral computations. We eventually state some regularity properties and the exponential decay of these solitons, drawing on \cite{bona1997}.

\subsection{Notations}

\begin{itemize}
\vspace{-0.2cm}
    \item In all this work, $C$ will denote a constant whose exact value we do not need to know, and which does not depend on the data of the problem. Its value may change from one line to another.
    \vspace{-0.2cm}
    \item For any $u\in L^2(\R)$ (or a Schwartz-class function), its Fourier transform is defined, for any $\xi \in \R$, by:
    \begin{align*}
        \mathcal{F}(u)(\xi)=\widehat{u}(\xi):=\frac{1}{\sqrt{2\pi}}\int_\R e^{-ix\xi}u(x)\dd x.
    \vspace{-0.7cm}
    \end{align*}
    \vspace{-0.7cm}
    \item The Sobolev space of regularity $s\in \R$ is denoted by 
    \begin{align*}
        H^s:=\{u\in L^2(\R); \ \|u\|_{H^s}^2:= \int_\R (1+\xi^2)^s|\widehat{u}(\xi)|^2\dd\xi <+\infty\}.
    \vspace{-0.7cm}
    \end{align*}
    \vspace{-0.7cm}
    \item Likewise, all the function spaces are assumed to be defined on $\R$ (for example, $L^\infty$ denotes $L^\infty(\R)$).
    \vspace{-0.2cm}
    \item For a function $u$ of time and space variables, $\|u\|_{H^s_x}$ denotes the norm $\|u(t,\cdot)\|_{H^s}$ for a fixed time $t$ and $s\in\R$.
    \vspace{-0.2cm}
    \item For $f$ a smooth function which grows at most polynomially at infinity, we define the Fourier multiplier $f(D)$ as, for any function $u$ admitting a Fourier transform,
    \begin{align*}
        f(D)u:=\mathcal{F}^{-1}(f(\cdot)\widehat{u}(\cdot)).
    \end{align*}
    \vspace{-0.7cm}
    \item With this notation, $\langle D\rangle:= (1+\lvert D\rvert^2)^\frac{1}{2}$ so $\|u\|_{H^s}=\|\langle D\rangle^su\|_{L^2}$ for any $u\in H^s$.
    \vspace{-0.2cm}
    \item For $f\in L^2$ and $g\in L^2$, their convolution product $f*g$ is defined by, for any $x\in\R$, $f*g(x):=\ds\int_\R f(x-y)g(y)\dd y$.
    \vspace{-0.2cm}
    \item  For a functional operator $A$, $\ds \frac{\delta A}{\delta u}$ represents its variational derivative which satisfies, for any $u \in L^2$ and $v \in L^2$, $\ds \frac{\dd}{\dd\varepsilon}A(u+\varepsilon v)\Big|_{\varepsilon=0} = \int_\R\frac{\delta A}{\delta u}(u) v$.
    \vspace{-0.2cm}
    \item For two functional operators $A$ and $B$, their commutator is $[A,B]:=AB-BA$.
\end{itemize}

\bigskip
\bigskip

\subsection{Physical context and equation}

The starting point of our work is the water-waves equations:

\begin{equation}
    \begin{cases}
        \ds\partial_t\zeta-\frac{1}{\mu}\mathcal{G}\psi=0,\\
        \ds\partial_t\psi+\zeta+\frac{\varepsilon}{2}(\partial_x\psi)^2 +\frac{\varepsilon}{\mu}\frac{\big(\frac{1}{\mu}\mathcal{G}\psi+\partial_x(\varepsilon\zeta)\partial_x\psi\big)^2}{2(1+\varepsilon^2\mu(\partial_x\zeta)^2)}=0
    \end{cases}
    \label{eq vagues}
\end{equation}
where $\zeta$, a function of time and horizontal space, corresponds to the graph of the free surface elevation, $\psi$ is the trace at the surface of the velocity potential and $\mathcal{G}$ is the Dirichlet-to-Neumann operator, defined for instance in Chapter 1 of \cite{lannes2013}.

In the physical context, the water-waves equations are got for a homogeneous, inviscid, incompressible and irrotational fluid in one horizontal dimension with a flat bottom and a surface which can be parametrised by a graph ($\zeta$), with no surface tension. We consider the following physical quantities: let $H_0$ be the characteristic depth of the fluid, $A$ the order of amplitude of the surface and $L$ be the characteristic horizontal propagation. We introduce the two following dimensionless quantities: $\mu:=\ds\frac{H_0^2}{L^2}$ is the shallowness parameter and $\varepsilon:=\ds\frac{A}{H_0}$ is the nonlinearity parameter.

For some $\mu_0>0$ and $C_0>0$, we will consider the long-wave asymptotic regime:
\begin{equation}
    \mathcal{A}_{LW}:=\{(\varepsilon,\mu), \ 0<\mu<\mu_0, \ 0<\varepsilon\les C_0\mu\}.
    \label{alw}
\end{equation}

In this work, we consider the scalar equation:
\begin{equation}
    \sqrt{\textup{id}-\mu a\partial_x^2}\partial_tu+\partial_xu+\mu b \partial_x^3u+\ds\frac{3}{2}\varepsilon u\partial_xu =0,
    \label{mon eq}
\end{equation}
where the unknown is $u:\R\times \R \to \R$. $a$ and $b$ are positive constants such that $\ds\frac{a}{2}+b=\frac{1}{6}$. The operator $\sqrt{\textup{id}-\mu a\partial_x^2}$ is defined with the Fourier transform $\mathcal{F}$: for any $\xi \in \R$ and $u\in H^1$,
\begin{align*}
    \mathcal{F}\big(\sqrt{\textup{id}-\mu a\partial_x^2}u\big)(\xi):= \sqrt{1+\mu a \xi^2}\widehat{u}(\xi).
\end{align*}

%In this work, we first introduce the derivation of this equation from the classical Boussinesq system, which derives itself from the water-waves equations as described in chapter 5 of \cite{lannes2013}. Then, we focus on the local and global existence of solutions of the associated Cauchy problem of our equation, for initial datum of regularity which we determine. To do so, we make a change of variable which makes the $H^\frac{1}{2}$-operator appear and allows to solve the Cauchy problem with Banach fixed point theorem. However, the existence time got by this way is not uniform with the parameters and we need to get a uniform energy estimate to get an explicit dependence on the parameter. Eventually, we prove the existence of solutions which propagate with constant speed and shape, called solitons, of the equation without parameters by solving a well chosen minimisation problem.\\
\bigskip

\bigskip
\noindent \textbf{Acknowledgments.}

The author would like to thank Benjamin Melinand for suggesting this equation. He thanks him and Raphaël Côte for the crucial help with the mathematical analysis and for their advice on the writing. He also thanks Jordan Berthoumieu for discussions on the existence of solitons.

\section{Derivation}
\ \ \ \ In this part, we prove that equation (\ref{mon eq}) can be derived from the water-waves equations. 
%We use here the same notations as Lannes in \cite{lannes2013} but here in one dimension. In particular, $\varepsilon$ and $\mu$ are small positive parameters. For some $\mu_0>0$ and $C_0>0$, we will consider the long-wave asymptotic regime:
%\begin{equation}
%    \mathcal{A}_{LW}:=\{(\varepsilon,\mu), \ 0<\mu<\mu_0, \ 0<\varepsilon\les C_0\mu\}.
%    \label{alw}
%\end{equation}
In \cite[subsection 5.1.3]{lannes2013}, Lannes has proved that, in this regime, the water-waves equations (\ref{eq vagues}) are consistent at order $O(\mu^2)$ (see \cite[definition 5.26]{lannes2013}) with the following Boussinesq system:
\begin{equation}
    \begin{cases}
        \ds\partial_t\zeta+\partial_xu+\varepsilon\partial_x(\zeta u)=0,\\
        \ds\big(\textup{id}-\frac{\mu}{3}\partial_x^2\big)\partial_tu+\partial_x\zeta+\varepsilon u\partial_xu=0.
    \end{cases}
    \label{eq Boussinesq}
\end{equation}

To derive the scalar model we want to get from this system, we draw inspiration from the chapter 7 of \cite{lannes2013} and assume that $\varepsilon=O(\mu)$. We seek an approximate solution $(\zeta_\textup{app},u_\textup{app})$ of (\ref{eq Boussinesq}) under the form
\begin{equation*}
    \begin{cases}
        \zeta_{\textup{app}}(t,x)=f(x-t,\mu t) + \mu\zeta_{1}(t,x,\mu t),\\
        u_{\textup{app}}(t,x)=f(x-t,\mu t) + \mu u_{1}(t,x,\mu t).
    \end{cases}
\end{equation*}

To make the notations shorter, we allow to not note the variables (which will thus be  implicit) in what follows. Let $\xi:=x-t$ and $\tau:=\mu t$. We write $\tilde{f}$ such that $\tilde{f}(\tau,\xi)= f(t,x)$. %=f\Big(\ds\frac{\tau}{\mu},\xi+\ds\frac{\tau}{\mu}\Big)$.
We plug the previous ansatz in the classical Boussinesq system (\ref{eq Boussinesq}) and we get:
\begin{equation*}
    \begin{cases}
    \partial_t\zeta_{\textup{app}} + \partial_xu_{\textup{app}}+\varepsilon\partial_x(\zeta_{\textup{app}} u_{\textup{app}}) = -\partial_\xi \tilde{f} +\partial_\xi \tilde{f} +\mu R_1^{(1)}+\mu^2R_1^{(2)}\\
    \big(\text{id}-\ds\frac{\mu}{3}\partial_x^2\big)\partial_tu_{\textup{app}}+\partial_x\zeta_{\textup{app}}+\varepsilon u_{\textup{app}}\partial_xu_{\textup{app}} =-\partial_\xi \tilde{f} +\partial_\xi \tilde{f}+\mu R_2^{(1)}+\mu^2R_2^{(2)}
    \end{cases}
\end{equation*}
where 
\begin{align*}
    R_1^{(1)}&=\partial_\tau \tilde{f}+\partial_t\zeta_{1}+\partial_xu_{1}+2\frac{\varepsilon}{\mu}\tilde{f}\partial_\xi \tilde{f},\\
    R_1^{(2)}&= \partial_\tau\zeta_{1}+\frac{\varepsilon}{\mu}\partial_x(f(\zeta_{1}+u_{1}))+\varepsilon\partial_x(\zeta_{1}u_{1}),\\
    R_2^{(1)}&=\partial_\tau \tilde{f}+\partial_tu_{1}+\partial_x\zeta_{1}+\frac{\varepsilon}{\mu}\tilde{f}\partial_\xi \tilde{f}+\frac{1}{3}\partial_\xi^3\tilde{f},\\
    R_2^{(2)}&=\partial_\tau u_{1}-\frac{1}{3}\partial_\xi^2(\partial_tu_{1}+\partial_\tau \tilde{f})+\frac{\varepsilon}{\mu}\partial_x(fu_{1})-\frac{\mu}{3}\partial_x^2\partial_\tau u_{1}
    +\varepsilon u_{1}\partial_xu_{1}.
\end{align*}

%{\color{orange}In the following, we denote by $R$ a remainder whose exact value has no importance, can change from one line to another and which is bounded uniformly with respect to $\mu$.}

% This gives the following equations:
%\begin{equation*}
%    \begin{cases}
%        \mu\big(\partial_\tau f+\partial_t\zeta_1+\partial_xu_1+\ds\frac{2\varepsilon}{\mu}f\partial_\xi f\big)=\mu^2R_1^{(2)},\\
%        \ds\mu\big(\partial_\tau f+\partial_tu_1+\partial_x\zeta_1+\frac{1}{3}\partial_\xi^3f+\frac{\varepsilon}{\mu} f\partial_\xi f\big)=\mu^2R_2^{(2)}.
%    \end{cases}
%\end{equation*}

In order to make this model consistent at order $O(\mu^2)$, we would like to impose that $R_1^{(1)}=R_2^{(1)}=0$. This can be expressed by the system
\begin{equation*}
    \begin{cases}
        \partial_\tau \tilde{f}+\partial_t\zeta_{1}+\partial_xu_{1}+2\ds\frac{\varepsilon}{\mu}\tilde{f}\partial_\xi \tilde{f}=0,\\
        \partial_\tau \tilde{f}+\partial_tu_{1}+\partial_x\zeta_{1}+\ds\frac{\varepsilon}{\mu}\tilde{f}\partial_\xi \tilde{f}+\ds\frac{1}{3}\partial_\xi^3\tilde{f}=0.
    \end{cases}
\end{equation*}

We define $w_+:=\zeta_1+u_1$ and $w_-:=\zeta_1-u_1$, and %add and subtract the previous equations to
get:
\begin{equation*}
    \begin{cases}                       
    \partial_tw_++\partial_xw_++2\partial_\tau \tilde{f}+\ds\frac{1}{3}\partial_\xi^3\tilde{f}+3\frac{\varepsilon}{\mu} \tilde{f}\partial_\xi \tilde{f}=0,\\
        \partial_tw_--\partial_xw_--\ds\frac{1}{3}\partial_\xi^3\tilde{f}+\frac{\varepsilon}{\mu} \tilde{f}\partial_\xi \tilde{f}=0.
    \end{cases}
\end{equation*}

To avoid a linear growth of $u$,  \cite[lemma 7.6]{lannes2013} shows that we have to impose 
\[2\partial_\tau \tilde{f}+\ds\frac{1}{3}\partial_\xi^3\tilde{f}+\ds\frac{3\varepsilon}{\mu} \tilde{f}\partial_\xi \tilde{f}=0.\]

We change the way of writing this equation by coming back to the variables $x$ and $t$.   Since $\xi:=x-t$, $\tau:=\mu t$ and $\tilde{f}(\tau,\xi)= f(t,x)$ we have $\partial_\tau \tilde{f}=\ds\frac{1}{\mu}\big(\partial_tf+\partial_xf\big)$ and $\partial_\xi \tilde{f}=\partial_xf$ so the previous equation becomes:
    %\[ \frac{2}{\mu}\big(\partial_tf+\partial_xf\big)+\frac{1}{3}\partial_x^3f+\frac{3\varepsilon}{\mu}f\partial_xf=0,\]
    %so that
    \[\partial_tf+\partial_xf+\frac{\mu}{6}\partial_x^3f+\frac{3\varepsilon}{2}f\partial_xf=0.
    \]

    In particular, since $\varepsilon=O(\mu)$, this gives that $\partial_tf+\partial_xf=O(\mu)$ so, for $a>0$ and $b> 0$ with $\ds\frac{a}{2}+b=\frac{1}{6}$, we get: 
\begin{align*}
    \frac{\mu}{6}\partial_x^3f=\mu\Big(\frac{a}{2}+b\Big)\partial_x^3f=\frac{\mu a}{2}\partial_x^3f+\mu b\partial_x^3f=\frac{-\mu a}{2}\partial_x^2\partial_tf+\mu b \partial_x^3f+O(\mu^2).
    \end{align*}
    Therefore,
    \begin{align*}
    \Big(\textup{id}-\frac{\mu a}{2}\partial_x^2\Big)\partial_tf+\partial_xf+\mu b\partial_x^3f+\frac{3\varepsilon}{2}f\partial_xf=O(\mu^2).
    \end{align*}
    We get here an equation similar to the Korteweg-de Vries one, but we want to make the non-local operator of our equation appear. For this, by an asymptotic expansion, we note that there exists $C>0$ such that for any $g\in H^{s+2}$, 
    \begin{align*}
    \|\sqrt{\textup{id}-\mu a\partial_x^2}g-\big(\textup{id}
    +\ds\frac{\mu a}{2}\partial_x^2\big)g\|_{H^s}\les C\mu^2\|g\|_{H^{s+2}},
    \end{align*}
    Thus, we also have:
    \begin{align*}
    \sqrt{\textup{id}-\mu a\partial_x^2}\partial_tf+\partial_xf+\mu b\partial_x^3f+\frac{3\varepsilon}{2}f\partial_xf=O(\mu^2).
    \end{align*}

We recognize the equation we are interesting in, up to a remainder term.
\bigskip

We first state a local existence time result (see theorem \ref{existence locale2}).
%In the next parts of this work, we will prove the following result (see theorem \ref{existence locale} and proposition \ref{estimée}):

\begin{theo}
    Let $s>\ds\frac{3}{2}$, $f_0\in H^s$ and $(\varepsilon,\mu)\in\mathcal{A}_\textup{LW}$.\\
    There exists $T_0>0$, which only depends on $\|f_0\|_{H^s}$, such that there is a unique solution    $f\in L^\infty\big(\big[0,\frac{T_0}{\varepsilon}\big];H^s\big)$ to equation \textup{(\ref{mon eq})}
    with the initial datum $f_0$.\\
    Moreover, $\|f\|_{H^s_x}\les C\big(T_0,\|f_0\|_{H^s}\big)$
    on $\big[0,\frac{T_0}{\varepsilon}\big]$.
\end{theo}
\bigskip

To make a rigorous derivation, we need the following local result.
%In the proof of corollary \ref{corol écart}, where we make the formal computations of the derivation, we will see that the remainder term is of order 2 in $\mu$, this is why we are interesting by the following result:

\begin{pro}\label{deriv écart}
    Let $s\ges0$, $T>0$, $C_1>0$ and $(\varepsilon,\mu)\in\mathcal{A}_\textup{LW}$.\\
    Let $f\in L^\infty([0,\frac{T}{\varepsilon}];H^{s+1})$ be a solution of equation \textup{(\ref{mon eq})} on $\big[0,\frac{T}{\varepsilon}\big]$ with $f(0,\cdot)=f_0\in H^{s+1}$ such that  $\|f\|_{L^\infty([0,\frac{T}{\varepsilon}];H^{s+1})}\les C_1$, and let $\Tilde{f}\in L^\infty([0,\frac{T}{\varepsilon}];H^{s+1})$ be a solution of
    \begin{equation*}\label{ecart}
        \begin{cases}
            \sqrt{\textup{id}-\mu a\partial_x^2}\partial_t\Tilde{f}+\partial_x\Tilde{f}+\mu b \partial_x^3\Tilde{f}+\ds\frac{3}{2}\varepsilon \Tilde{f}\partial_x\Tilde{f} =R\mu^2,\\
            \Tilde{f}(0,\cdot)=f_0
        \end{cases}
    \end{equation*}
    with $\|\tilde{f}\|_{L^\infty([0,\frac{T}{\varepsilon}];H^{s+1})}\les C_1$ and %where $R$ is a remainder which is uniformly bounded with $\mu$, with
    $\|R\|_{L^\infty([0,\frac{T}{\varepsilon}];H^s)}\les C_1$.\\
    Then, for any $t\in \big[0,\frac{T}{\varepsilon}\big]$, there exists $C>0$ such that $\|\Tilde{f}-f\|_{L^\infty([0,t];H^s)}\les Ct\mu^2e^{Ct\varepsilon}$.
\end{pro}

\begin{dem}
    Let $h_-:=\Tilde{f}-f$ and $h_+:=\Tilde{f}+f$. After some computations, we get:
    %By computing the difference of both equations:
    %\begin{align*}
     %   \sqrt{\textup{id}-\mu a\partial_x^2}\partial_tf+\partial_xf+\mu b \partial_x^3f+\ds\frac{3}{2}\varepsilon f\partial_xf &=0,\\
     %   \sqrt{\textup{id}-\mu a\partial_x^2}\partial_t\Tilde{f}+\partial_x\Tilde{f}+\mu b \partial_x^3\Tilde{f}+\ds\frac{3}{2}\varepsilon \Tilde{f}\partial_x\Tilde{f} &=R\mu^2,
    %\end{align*}
    %we get:
    %\begin{align*}
    %    \sqrt{\textup{id}-\mu a\partial_x^2}\partial_th+\partial_xh+\mu b \partial_x^3h+\ds\frac{3\varepsilon}{2} (\Tilde{f}\partial_x\Tilde{f}-f\partial_xf) &=R\mu^2
    %\end{align*}
    %with $\Tilde{f}\partial_x\Tilde{f}-f\partial_xf=\ds\frac{1}{2}\partial_x(\Tilde{f}^2-f^2)=\frac{1}{2}\partial_x(h(\Tilde{f}+f))$ so
    \begin{align*}
        \partial_th_-+\frac{\partial_x+\mu b\partial_x^3}{\sqrt{\textup{id}-\mu a\partial_x^2}}h_-+\ds\frac{3\varepsilon}{4} \frac{\partial_x}{\sqrt{\textup{id}-\mu a\partial_x^2}}(h_-h_+) &=\mu^2\frac{1}{\sqrt{\textup{id}-\mu a\partial_x^2}}R.
    \end{align*}
    We recall that $\langle D\rangle:= (1+\lvert D\rvert^2)^\frac{1}{2}$. %To get an estimate, 
    We apply $\langle D\rangle^s$ to the previous equation, multiply it by $\langle D\rangle^sh_-$ and integrate over $\R$:
    \begin{align*}
        \frac{1}{2}\frac{\dd}{\dd t}\Big(\|h_-\|_{H^s}^2\Big)+\int_\R\frac{\partial_x +\mu b\partial_x^3}{\sqrt{\textup{id}-\mu a\partial_x^2}}\langle D\rangle^sh_-\langle D\rangle^sh_- &+ \frac{3\varepsilon}{4}\int_\R\langle D\rangle^s\frac{\partial_x}{\sqrt{\textup{id}-\mu a\partial_x^2}}(h_-h_+)\langle D\rangle^sh_-\\
        &\ \ \ \ \ \ \ \ \ \ \ =\mu^2\int_\R\frac{1}{\sqrt{\textup{id}-\mu a\partial_x^2}}\langle D\rangle^sR\langle D\rangle^sh_-.
    \end{align*}
    %By antisymmetry, the second term is equal to zero.\\
    
    To estimate the third term, we introduce a commutator:
    \begin{align*}
        \langle D\rangle^s\frac{\partial_x}{\sqrt{\textup{id}-\mu a\partial_x^2}}(h_-h_+) = h_+\frac{\partial_x}{\sqrt{\textup{id}-\mu a\partial_x^2}}\big(\langle D \rangle^sh_-\big)+\Big[\langle D\rangle^s\frac{\partial_x}{\sqrt{\textup{id}-\mu a\partial_x^2}},h_+\Big]h_-
    \end{align*}
    with, by anti-symmetry of the operator $\ds \frac{\partial_x}{\sqrt{\textup{id}-\mu a\partial_x^2}}$,
    \begin{align*}
        \int_\R h_+\frac{\partial_x}{\sqrt{\textup{id}-\mu a\partial_x^2}}\big(\langle D \rangle^sh_-\big) \langle D \rangle^sh_-&=-\int_\R \langle D \rangle^sh_-\frac{\partial_x}{\sqrt{\textup{id}-\mu a\partial_x^2}}\big(h_+ \langle D \rangle^sh_-\big)\\
        &=-\int_\R h_+\frac{\partial_x}{\sqrt{\textup{id}-\mu a\partial_x^2}}\big(\langle D \rangle^sh_-\big)\langle D \rangle^sh_- \\& \ \ \ \ \ \ \ - \int_\R \Big(\Big[\frac{\partial_x}{\sqrt{\textup{id}-\mu a\partial_x^2}},h_+\Big]\langle D\rangle^sh_-\Big)\langle D \rangle^sh_-
    \end{align*}
    so
    \begin{align*}
        \int_\R h_+\frac{\partial_x}{\sqrt{\textup{id}-\mu a\partial_x^2}}\big(\langle D \rangle^sh_-\big) \langle D \rangle^sh_- = -\frac{1}{2}\int_\R \Big(\Big[\frac{\partial_x}{\sqrt{\textup{id}-\mu a\partial_x^2}},h_+\Big]\langle D\rangle^sh_-\Big)\langle D \rangle^sh_-.
    \end{align*}
    Therefore,
    \begin{align*}
        \left\lvert \int_\R\langle D\rangle^s\frac{\partial_x}{\sqrt{\textup{id}-\mu a\partial_x^2}}(h_-h_+)\langle D\rangle^sh_-\right\rvert 
        &\les \frac{1}{2}\left\lvert \int_\R \Big(\Big[\frac{\partial_x}{\sqrt{\textup{id}-\mu a\partial_x^2}},h_+\Big]\langle D \rangle^sh_-\Big)\langle D\rangle^sh_-\right\rvert\\
        & \ \ \ \ \ +\left\lvert \int_\R \Big(\Big[\langle D\rangle^s\frac{\partial_x}{\sqrt{\textup{id}-\mu a\partial_x^2}},h_+\Big]h_-\Big)\langle D\rangle^sh_-\right\rvert.
    \end{align*}
    Then,
    \begin{align*}
        \left\lvert \int_\R \Big(\Big[\frac{\partial_x}{\sqrt{\textup{id}-\mu a\partial_x^2}},h_+\Big]\langle D \rangle^sh_-\Big)\langle D\rangle^sh_-\right\rvert &\les \left\|\Big[\frac{\partial_x}{\sqrt{\textup{id}-\mu a\partial_x^2}},h_+\Big]\langle D\rangle^sh_-\right\|_{L^2_x}\|h_-\|_{H^s_x}\\
        &\les C\|h_+\|_{H^{s+1}_x}\|h_-\|_{H^s_x}^2,
    \end{align*}
    and, by lemma \ref{estim comm1},
    \begin{align*}
        \left\lvert \int_\R \Big(\Big[\langle D \rangle^s\frac{\partial_x}{\sqrt{\textup{id}-\mu a\partial_x^2}},h_+\Big]h_-\Big)\langle D\rangle^sh_-\right\rvert &\les \left\|\Big[\langle D\rangle^s\frac{\partial_x}{\sqrt{\textup{id}-\mu a\partial_x^2}},h_+\Big]h_-\right\|_{L^2_x}\|h_-\|_{H^s_x}\\
        &\les C\|h_+\|_{H^{s+1}_x}\|h_-\|_{H^s_x}^2,
    \end{align*}   
    Hence,
    \begin{align*}
        \frac{1}{2}\frac{\dd}{\dd t}\Big(\|h_-\|_{H^s_x}^2\Big)&\les C\varepsilon\|h_+\|_{H^{s+1}_x}\|h_-\|_{H^s_x}^2+\mu^2\left\|\frac{1}{\sqrt{\textup{id}-\mu a\partial_x^2}}\langle D\rangle^sR\right\|_{L^2_x}\|\langle D\rangle^s h_-\|_{L^2_x}\\
        %&\les C\varepsilon\|\Tilde{f}+f\|_{H^{s+1}}\|h\|_{H^s}^2+\mu^2\left\|R\right\|_{H^s}\|h\|_{H^s}\\
        &\les C\varepsilon\|h_+\|_{L^\infty([0,\frac{T}{\varepsilon}];H^{s+1})}\|h_-\|_{H^s_x}^2+\mu^2\left\|R\right\|_{H^s_x}\|h_-\|_{H^s_x}.
    \end{align*}
    Defining for $t\in \big[0,\frac{T}{\varepsilon}\big]$, $y(t):=\underset{\tau\in[0,t]}{\textup{sup}}\|h_-(\tau,\cdot)\|_{H^s}$ and integrating the previous inequality in time, it follows from a standard argument that:
    %and writing $\tilde{C}:=C\|\Tilde{f}+f\|_{L^\infty([0,\frac{T}{\varepsilon}];H^{s+1})}$, we get:
    %\begin{align*}                      
    %y(t)^2 &\les \tilde{C}\varepsilon\int_0^t\|h(\tau,\cdot)\|_{H^s}^2\dd\tau +\mu^2\int_0^t\|R(\tau,\cdot)\|_{H^s}\|h(\tau,\cdot)\|_{H^s}\dd\tau\\
    %y(t)^2 &\les \tilde{C}\varepsilon y(t)\int_0^ty(\tau)\dd\tau + \mu^2 y(t)\int_0^t\|R(\tau,\cdot)\|_{H^s}\dd\tau.
    %\end{align*}
    %If $y(t)\neq 0$ then the last inequality becomes
    \begin{align*}
        y(t) &\les C\varepsilon\|h_+\|_{L^\infty([0,\frac{T}{\varepsilon}];H^{s+1})} \int_0^ty(\tau)\dd\tau + \mu^2 \int_0^t\|R(\tau,\cdot)\|_{H^s}\dd\tau.
    \end{align*}
    Since $f(0,\cdot)=\Tilde{f}(0,\cdot)$, one has $h(0,\cdot)=0$ so $y(0)=0$ and the Grönwall lemma gives, still for $t\in \big[0,\frac{T}{\varepsilon}\big]$:
    \vspace{-0.5cm}
    \begin{align*}
            y(t)\les \mu^2t\|R\|_{L^\infty([0,\frac{T}{\varepsilon}];H^s)}e^{C\varepsilon t\|h_+\|_{L^\infty([0,\frac{T}{\varepsilon}];H^{s+1})}},
    \vspace{0cm}
    \end{align*}
    which allows to conclude: $\|\Tilde{f}-f\|_{L^\infty([0,t];H^s)}\les C_1t\mu^2e^{2C_1t\varepsilon}$
    \qed
\end{dem}
\bigskip

Now, we can estimate the error between the solution of equation (\ref{mon eq}) and the solution of the following Korteweg-de Vries (KdV) equation:
\vspace{0cm}
\begin{equation}
    \partial_tf_\textup{KdV}+\partial_xf_\textup{KdV}+\frac{\mu}{6}\partial_x^3f_\textup{KdV}+\frac{3}{2}\varepsilon f_\textup{KdV}\partial_xf_\textup{KdV} =0.
    \label{kdv}
\end{equation}

It is well known (see for example \cite[theorem 2.1]{kenig1993}) that for all $s\ges 1$, $T>0$ and $f_0\in H^s$, there exists a unique solution $f_\textup{KdV}\in \mathcal{C}^0([0,T];H^s)$ to equation (\ref{kdv}) with the initial datum $f_0$, and one has $\|f\|_{L^\infty([0,T]);H^s)}\les C(T,\|f_0\|_{H^s})$.
\bigskip

We can estimate the difference between the solutions of this equation and of equation (\ref{mon eq}):

\begin{cor}
    Let $s\ges 0$, $T>0$, $(\varepsilon,\mu)\in \mathcal{A}_{LW}$ and $f_0\in H^{s+5}$.\\
    If $f$ is a solution of equation \textup{(\ref{mon eq})} and $f_\textup{KdV}$ is a solution of equation \textup{(\ref{kdv})} with the same initial datum $f(0,\cdot)=f_\textup{KdV}(0,\cdot)=f_0$ then, there exists $C>0$, only depending on $\|f_0\|_{H^{s+5}}$ such that, for any $t\in \big[0,\frac{T}{\varepsilon}\big]$, 
    \begin{align*}
        \|f-f_\textup{KdV}\|_{L^\infty([0,t];H^s)}&\les Ct\mu^2e^{Ct\varepsilon}.
    \end{align*}
    \label{corol écart}
    \vspace{-0.5cm}
\end{cor}

\begin{dem}
    Let us prove that $f_\textup{KdV}$ is an approximate solution of (\ref{mon eq}) at order two in $\mu$.\\
    It satisfies: 
    \begin{align*}
    \partial_tf_\textup{KdV}=-\partial_xf_\textup{KdV}-\frac{\mu}{6}\partial_x^3f_\textup{KdV}-\frac{3}{2}\varepsilon f_\textup{KdV}\partial_xf_\textup{KdV}
    \end{align*}
    so
    \begin{align*}
        \sqrt{\textup{id}-\mu a\partial_x^2}\partial_tf_\textup{KdV}&=\partial_tf_\textup{KdV}-\frac{\mu a}{2}\partial_x^2(\partial_tf_\textup{KdV})+\Big(\sqrt{\textup{id}-\mu a\partial_x^2}\partial_tf_\textup{KdV}-\big(\textup{id}-\frac{\mu a}{2}\partial_x^2\big)\partial_tf_\textup{KdV}\Big)\\
        &=\partial_tf_\textup{KdV}-\frac{\mu a}{2}\partial_x^2\big(-\partial_xf_\textup{KdV}-\frac{\mu}{6}\partial_x^3f_\textup{KdV}-\frac{3}{2}\varepsilon f_\textup{KdV}\partial_xf_\textup{KdV}\big)\\&\ \ \ \ \   +\Big(\sqrt{\textup{id}-\mu a\partial_x^2}\partial_tf_\textup{KdV}-\big(\textup{id}-\frac{\mu a}{2}\partial_x^2\big)\partial_tf_\textup{KdV}\Big)\\
        &=\partial_tf_\textup{KdV}+\frac{\mu a}{2}\partial_x^3f_\textup{KdV}+\frac{\mu^2a}{12}\partial_x^5f_\textup{KdV}+\frac{3\mu a\varepsilon}{8}\partial_x^2(\partial_x(f_\textup{KdV}^2))\\&\ \ \ \ \   +\Big(\sqrt{\textup{id}-\mu a\partial_x^2}\partial_tf_\textup{KdV}-\big(\textup{id}-\frac{\mu a}{2}\partial_x^2\big)\partial_tf_\textup{KdV}\Big)\\
        &=\partial_tf_\textup{KdV}+\frac{\mu a}{2}\partial_x^3f_\textup{KdV}+\mu^2\Bigg(\frac{a}{12}\partial_x^5f_\textup{KdV}+\frac{3a\varepsilon}{8\mu}\partial_x^3(f_\textup{KdV}^2)\\&\ \ \ \ \   +\frac{1}{\mu^2}\Big(\sqrt{\textup{id}-\mu a\partial_x^2}\partial_tf_\textup{KdV}-\big(\textup{id}-\frac{\mu a}{2}\partial_x^2\big)\partial_tf_\textup{KdV}\Big)\Bigg),
    \end{align*}
    where we recall that $\ds\frac{\varepsilon}{\mu}$ is bounded since $(\varepsilon,\mu)\in \mathcal{A}_{LW}$. Hence, for
    \begin{align*}
        R:=\frac{a}{12}\partial_x^5f_\textup{KdV}+\frac{3a\varepsilon}{8\mu}\partial_x^3(f_\textup{KdV}^2)+\frac{1}{\mu^2}\Big(\sqrt{\textup{id}-\mu a\partial_x^2}\partial_tf_\textup{KdV}-\big(\textup{id}-\frac{\mu a}{2}\partial_x^2\big)\partial_tf_\textup{KdV}\Big),
    \end{align*}
    we have:
    \begin{align*}
        \sqrt{\textup{id}-\mu a\partial_x^2}\partial_tf_\textup{KdV}&=-\partial_xf_\textup{KdV}-\frac{\mu}{6}\partial_x^3f_\textup{KdV}-\frac{3}{2}\varepsilon f_\textup{KdV}\partial_xf_\textup{KdV}+\frac{\mu a}{2}\partial_x^3f_\textup{KdV}+\mu^2R.
    \end{align*}
    Furthermore, we have intentionally assumed that $\ds\frac{a}{2}+b=\frac{1}{6}$ so the previous equation becomes:
    \begin{align*}
        \sqrt{\textup{id}-\mu a\partial_x^2}\partial_tf_\textup{KdV}+\partial_xf_\textup{KdV}+\mu b\partial_x^3f_\textup{KdV}+\frac{3}{2}\varepsilon f_\textup{KdV}\partial_xf_\textup{KdV}=\mu^2R.
    \end{align*}
    We recognise equation (\ref{mon eq}) up to the remainder $R$ which satisfies $\|R\|_{H^s}\les C(\|f_\textup{KdV}\|_{H^{s+5}})$.\\
    Consequently, we can use proposition \ref{deriv écart} and conclude.
    \qed
\end{dem}
\bigskip

This leads to the following result which gives the error between the solutions of Boussinesq system (\ref{eq Boussinesq}) and equation (\ref{mon eq}):

\begin{theo}
    Let $f_0\in H^{s+5}$ with $s\ges0$ and $\mu_0>0$.\\
There exists a time $T>0$ such that, for all $(\varepsilon,\mu)\in\mathcal{A}_\textup{LW}$ with $\mu\in(0,\mu_0)$,\\
\textit{i)} there is a unique classical solution $(\zeta_B,u_B)$ of \textup{(\ref{eq Boussinesq})} with initial datum $(f_0,f_0)$ on $\big[0,\frac{T}{\varepsilon}\big]$,\\
\textit{ii)} there is a unique classical solution $f$ of \textup{(\ref{mon eq})} with initial datum $f_0$ on $[0,T]$,\\
\textit{iii)} if we define $(\zeta_\textup{app}(t,x),u_\textup{app}(t,x)):=(f(x-t,\mu t),f(x-t,\mu t))$ then we have the following
error estimate: for all $t\in\big[0,\frac{T}{\varepsilon}\big]$,
\vspace{-0.5cm}
\[\|(\zeta_B,u_B)-(\zeta_\textup{app},u_\textup{app})\|_{L^\infty([0,t];H^s)}\les C \mu \Big(\frac{t}{1+t}+\mu t\Big)
\vspace{-0.5cm}
\]
where $C$ only depends on $T$, $\mu_0$ and $\|f_0\|_{H^{s+1}}$.

\end{theo}

\begin{dem}
    \textit{i)} This result is well known and can be adapted from \cite[theorem 2.1]{bona2002}.\\
    \textit{ii)} This will be proved later in theorem \ref{existence locale2}.\\
    \textit{iii)} The idea is to interleave the solution $f_\textup{KdV}$ the solution of (\ref{kdv}) with $f_\textup{KdV}(0,\cdot)=f_0$. For any $t\in \big[0,\frac{T}{\varepsilon}\big]$, we have:
    \begin{align*}
        &\|(\zeta_B,u_B)-(\zeta_\textup{app},u_\textup{app})\|_{L^\infty([0,t];H^s)}\\
        &\ \ \ \ \ \les  \|(\zeta_B,u_B)-(f_\textup{KdV},f_\textup{KdV})\|_{L^\infty([0,t];H^s)}+ \|(f_\textup{KdV},f_\textup{KdV})-(\zeta_\textup{app},u_\textup{app})\|_{L^\infty([0,t];H^s)}.
    \end{align*}
    
    To estimate the first term, we can adapt the proof of \cite[theorem 3.12]{melinand2018} or \cite{bona2005} to get:
    \begin{align*}
        \|(\zeta_B,u_B)-(f_\textup{KdV},f_\textup{KdV})\|_{L^\infty([0,t];H^s)}\les C\mu\Big(\frac{t}{1+t}+\mu t\Big).
    \end{align*}
    
    To estimate the second one, since $(\zeta_\textup{app}(t,x),u_\textup{app}(t,x)):=(f(x-t,\mu t),f(x-t,\mu t))$, we are lead to estimate the norm of the difference of $f$ and $f_\textup{KdV}$. We made it in the previous corollary where we obtained:
    \begin{align*}
        \|f-f_\textup{KdV}\|_{L^\infty([0,t];H^s)}&\les Ct\mu^2e^{Ct\varepsilon}.
    \end{align*}
    Since %$\mu \in (0,\mu_0)$ (because $(\varepsilon,\mu)\in\mathcal{A}_\textup{LW}$) and $t\in\big[\frac{T}{\varepsilon}\Big]$, 
    $t\les \ds\frac{T}{\varepsilon}$, we have $ Ct\mu^2e^{Ct\varepsilon}\les Ct\mu^2$.
    %, where $C$ also depends on $\mu_0$ here.
    
    Gathering the previous two estimates, we obtain:
    \begin{align*}
        \|(\zeta_B,u_B)-(\zeta_\textup{app},u_\textup{app})\|_{L^\infty([0,t];H^s)}\les C\mu\Big(\frac{t}{1+t}+\mu t\Big),
    \end{align*}
    where $C$ depends on $\mu_0$, $T$ and $\|f_0\|_{H^{s+1}}$ (by the computations made before).
    \qed
\end{dem}
\bigskip

Since we got equation (\ref{mon eq}) from the classical Boussinesq system (\ref{eq Boussinesq}) by an asymptotic expansion at order $O(\mu)$ on a time interval $\big[0,\frac{T}{\varepsilon}\big]$%according to the previous theorem
, and since the water-waves equations (\ref{eq vagues}) are consistent at order $O(\mu^2)$ with (\ref{eq Boussinesq}) in the long-wave asymptotic regime $\mathcal{A}_\textup{LW}$ given by (\ref{alw}) (see for instance \cite[subsection 5.1.3]{lannes2013} or \cite[corollary 7.2]{lannes2013}), we eventually have the following result:

\begin{pro}
    In the long-wave asymptotic regime $\mathcal{A}_\textup{LW}$, the water-waves equations \textup{(\ref{eq vagues})} are consistent at order $O(\mu)$ on a time interval $\big[0,\frac{T}{\varepsilon}\big]$ with equation \textup{(\ref{mon eq})}.
\end{pro}

\section{Local and global existence}

\ \ \ \ In this section, we focus on the existence of a solution of the following Cauchy problem, associated with our equation (\ref{mon eq}):
    \begin{equation}
        \begin{cases}
            \sqrt{\textup{id}-\mu a\partial_x^2}\partial_tu+\partial_xu+\mu b \partial_x^3u+\ds\frac{3}{2}\varepsilon u\partial_xu =0,\\
            u(t=0,\cdot)=u_0.
        \end{cases}
         \label{mon eq Cauchy}
    \end{equation}
    
We begin by proving that there exists a unique local solution by using an energy estimate. This requires for the initial datum to be in a Sobolev space of order $s>\ds\frac{3}{2}$ and gives an existence time which does not depend on the parameters $\mu$ and $\varepsilon$ in theorem \ref{existence locale2}. Next, we make a change of variable to make the $H^\frac{1}{2}$-norm appear and get the existence of a unique local solution by the Banach fixed-point theorem and dispersive estimates, for a initial datum of less regularity : in a Sobolev space of order $s>\ds\frac{1}{2}$, see theorem \ref{existence locale}). Finally, we prove that this problem actually admits a unique global solution in theorem \ref{existence globale 1/2} and \ref{existence globale2}.

\subsection{Local existence}

\ \ \ \ To prove the existence of a local solution of problem (\ref{mon eq Cauchy}), we need an energy estimate, uniformly with the parameters $\varepsilon$ and $\mu$:\\

\begin{pro}\label{estimée2}
   % For $\ds s>\frac{3}{2}$, if a smooth function $u\in H^s$ solves \textup{(\ref{mon eq})} then $\ds\frac{\dd}{\dd t}\Big(\|u\|_{H^s_x}^2\Big)\les C\varepsilon\|\partial_xu\|_{L^\infty_x}\|u\|_{H^s_x}^2$.
   For $\ds s>\frac{3}{2}$, if a smooth function $u\in H^s$ solves \textup{(\ref{mon eq})} then $\ds\frac{\dd}{\dd t}\Big(\|u\|_{H^s_x}^2\Big)\les C\varepsilon\|u\|_{H^s_x}^3$.
\end{pro}

\begin{dem}
    Let $s>\ds\frac{3}{2}$ and $u\in H^s$ be a smooth solution of (\ref{mon eq}):
    \begin{align*}
    \vspace{-0.5cm}
        \sqrt{\textup{id}-\mu a\partial_x^2}\partial_tu+\partial_xu+\mu b \partial_x^3u+\ds\frac{3}{2}\varepsilon u\partial_xu =0.
    \end{align*}
    By dividing by the operator $\sqrt{\textup{id}-\mu a\partial_x^2}$, we get:
    \[ \partial_tu+\frac{\partial_x+\mu b\partial_x^3}{\sqrt{\textup{id}-\mu a\partial_x^2}}u+\frac{3\varepsilon}{4}\frac{\partial_x}{\sqrt{\textup{id}-\mu a\partial_x^2}}(u^2) =0. \]
    Since $s>\ds\frac{3}{2}$, Sobolev injection gives that $\partial_xu\in L^\infty$. We apply $\langle D\rangle^s$ to the previous equation, multiply it by $\langle D\rangle^su$ and integrate over $\R$ to get:
    \begin{equation*}
       \int_\R \partial_t\langle D\rangle^su\langle D\rangle^su+\int_\R\frac{\partial_x+\mu b\partial_x^3}{\sqrt{\textup{id}-\mu a\partial_x^2}}(\langle D\rangle^su)\langle D\rangle^su+\frac{3\varepsilon}{4}\int_\R\langle D\rangle^su\langle D\rangle^s\frac{\partial_x}{\sqrt{\textup{id}-\mu a\partial_x^2}}(u^2) =0
    \end{equation*}
    with, for the first term,
    \begin{align*}
        \int_\R \partial_t\langle D\rangle^su\langle D\rangle^su&=\frac{1}{2}\frac{\dd}{\dd t}\Big(\|u\|_{H^s_x}^2\Big)
    \end{align*}
    and the second term is equal to zero by antisymmetry.

    Therefore, we are led to estimate the last term $\ds \int_\R\langle D\rangle^su\langle D\rangle^s\frac{\partial_x}{\sqrt{\textup{id}-\mu a\partial_x^2}}(u^2)$. For this, we first note that $\langle D\rangle^s$ and $\partial_x$ commute as two Fourier multipliers. Then,
    \begin{align*}
        \int_\R\langle D\rangle^su\langle D\rangle^s\frac{\partial_x}{\sqrt{\textup{id}-\mu a\partial_x^2}}(u^2) &= \int_\R\partial_x\langle D\rangle^s\frac{\textup{id}}{\sqrt{\textup{id}-\mu a\partial_x^2}}(u^2)\langle D\rangle^su\\
        &= -2 \int_\R \langle D\rangle^s\Big(\frac{\textup{id}}{\sqrt{\textup{id}-\mu a\partial_x^2}}(u\partial_xu)\Big)\langle D\rangle^su\\
        &=-2\int_\R\langle D\rangle^su\langle D\rangle^s\frac{\partial_x}{\sqrt{\textup{id}-\mu a\partial_x^2}}(u^2)\\
        &\ \ \ +2\int_\R\langle D\rangle^s\Bigg[\frac{\textup{id}}{\sqrt{\textup{id}-\mu a\partial_x^2}},u\Bigg]\partial_xu\langle D\rangle^s u.
    \end{align*}

    We recognize the first term and use next the Cauchy-Schwarz inequality:

    \begin{align*}
        \left| \int_\R\langle D\rangle^su\langle D\rangle^s\frac{\partial_x}{\sqrt{\textup{id}-\mu a\partial_x^2}}(u^2) \right| &= \frac{2}{3}\left| \int_\R\langle D\rangle^s\Bigg[\frac{\textup{id}}{\sqrt{\textup{id}-\mu a\partial_x^2}},u\Bigg]\partial_xu\langle D\rangle^s u\right|\\
        &\les C \left\|\Bigg[\frac{\textup{id}}{\sqrt{\textup{id}-\mu a\partial_x^2}},u\Bigg]\partial_xu\right\|_{H^s}\|u\|_{H^s}.
    \end{align*}

    Therefore, by lemma \ref{estim comm2}, we get, still with constants which do not depend on $\mu$:

    \begin{align*}
        \left| \int_\R\langle D\rangle^su\langle D\rangle^s\frac{\partial_x}{\sqrt{\textup{id}-\mu a\partial_x^2}}(u^2) \right| &\les C\big(\|\partial_xu\|_{L^\infty}\|\partial_xu\|_{H^{s-1}}+\|\partial_xu\|_{L^\infty}\|u\|_{H^s}\big)\|u\|_{H^s}\\
        &\les C \|\partial_xu\|_{L^\infty}\|u\|_{H^s}^2\\
        &\les C\|u\|_{H^s}^3 \textup{ (since } s>\frac{3}{2}).
    \end{align*}

    Hence, using the equality
    \begin{align*}
        \frac{1}{2}\frac{\dd}{\dd t}\Big(\|u\|_{H^s_x}^2\Big) = \frac{-3\varepsilon}{4}\int_\R\langle D\rangle^su\langle D\rangle^s\frac{\partial_x}{\sqrt{\textup{id}-\mu a\partial_x^2}}(u^2),
    \end{align*}
    we can conclude: $\ds\frac{\dd}{\dd t}\Big(\|u\|_{H^s_x}^2\Big)\les C\varepsilon\|u\|_{H^s_x}^3$. \qed
    \end{dem}
    \bigskip

It allows to get a local existence result with an existence time which is uniform with $\mu$:

\begin{theo}
    %Let $a>0$ and $b>0$ be such that $\ds\frac{a}{2}+b=\frac{1}{6}$.\\
    If $s >\ds\frac{3}{2}$ and $u_0 \in H^s$ then there exists $T_0>0$, which does not depend on $\varepsilon$ and $\mu$, such that for any $(\varepsilon,\mu)\in\mathcal{A}_\textup{LW}$, the Cauchy problem \textup{(\ref{mon eq Cauchy})} has a unique solution $u \in L^\infty\big(\big[0,\frac{T_0}{\varepsilon}\big];H^s\big)$.\\
    Moreover, $\|u\|_{H^s_x}\les C\big(T_0,\|u_0\|_{H^s}\big)$
    on $\big[0,\frac{T_0}{\varepsilon}\big]$.
    \label{existence locale2}
\end{theo}

\begin{dem}
    To prove this rigorously, the same regularisation process as the one reported by Tzvetkov in the introduction of \cite{tzvetkov} works here and we do not detail it.
    
    By the previous energy estimate, we have $\ds\frac{\dd}{\dd t}\Big(\|u\|_{H^s_x}^2\Big)\les C\varepsilon\|u\|_{H^s_x}^3$. Let $y(t):=\|u(t,\cdot)\|_{H^s}$ for a $t>0$. We can assume that $y(t)\neq 0$ and $u_0\neq 0$ because else, $u$ would be equal to zero and a global solution of (\ref{mon eq Cauchy}). We have: $\ds\frac{\dd}{\dd t}\big(y(t)^2\big)\les C\varepsilon y(t)^3$ so $y'(t) \les C\varepsilon y(t)^2$.\\
    By integrating in time between $0$ and $t$, we get:
    $\ds -\frac{1}{y(t)}+\frac{1}{y(0)}\les C\varepsilon t$ so $y(t)\les\ds\frac{y(0)}{1-C\varepsilon y(0)t}$.
    Therefore, by this energy estimate, there exists a time $T_0$ which depends on $u_0$ (and not on $\mu$ and $\varepsilon$) such that problem (\ref{mon eq Cauchy}) has a unique solution $u$ on $\big[0,\frac{T_0}{\varepsilon}\big]$.\\
    Finally, for $t\in \big[0,\frac{T_0}{\varepsilon}\big]$, we have $\ds y(t)\les \ds\frac{y(0)}{1+Cy(0)T_0}$ so we have well $\|u\|_{H^s_x}\les C\big(T_0,\|u_0\|_{H^s}\big)$
    on $\big[0,\frac{T_0}{\varepsilon}\big]$.
    \qed
\end{dem}
\bigskip

Therefore, problem (\ref{mon eq Cauchy}) admits a unique local solution for a initial datum in a Sobolev space of regularity strictly greater than $\ds\frac{3}{2}$. There is also continuity of the flow map, which can be proved exactly as reported in \cite{tzvetkov}.

\subsection{Local existence after a change of variable}

\ \ \ \ Now, we want to improve the previous result: we would like to require less regularity for the initial datum and a global existence result. It is possible but requires the use of estimates which are not uniform with the parameters $\varepsilon$ and $\mu$. To do so, we will in this subsection make a change of variable and prove a local existence \ref{existence locale} result by using the Banach fixed-point theorem. The study of the global solution will be made it in the next subsection. 

To recognize the $H^\frac{1}{2}$-operator, let $\tau:=\ds\sqrt{\mu a}t$, $y:=\ds\frac{1}{\sqrt{\mu a}}x$ and $v(\tau,y):=u(t,x)$ where $u$ is supposed to solve (\ref{mon eq}). We have $\partial_\tau v=\ds\frac{1}{\sqrt{\mu a}}\partial_tu$ and $\partial_y v=\sqrt{\mu a}\partial_x u$ so equation (\ref{mon eq}) becomes:
%\[\sqrt{\textup{id}-\partial_y^2}\partial_s\Big(\frac{1}{\sqrt{\mu a}}v\Big)+\frac{1}{\sqrt{\mu a}}\partial_yv+\frac{\mu b}{\mu a \sqrt{\mu a}} \partial_y^3v+\frac{3}{2}\varepsilon v\frac{1}{\sqrt{\mu a}}\partial_yv =0.\]
%Multiplying it by $\sqrt{\mu a}$, we get:
\begin{equation}
    \sqrt{\textup{id}-\partial_y^2}\partial_\tau v+\partial_yv+\alpha \partial_y^3v+\frac{3}{2}\varepsilon v\partial_yv =0,
    \vspace{-0.2cm}
    \label{mon eq'}
\end{equation}
where $\alpha:=\ds\frac{b}{a}>0$.
%and coming back to the notation with $u$ of variables $t$ and $x$, this equation can be written:
%\begin{equation}
%    \ds \sqrt{\textup{id}-\partial_x^2}\partial_tu+\partial_xu+\alpha \partial_x^3u+\frac{3}{2}\varepsilon u\partial_xu =0.
%    \label{mon eq'}
%\end{equation}
We note that the parameter $\mu$ does not appear anymore because of this change of variable so the following results of this section will not be uniform in this parameter.

With this change of variable, we are interesting in proving that the Cauchy problem:
\begin{equation}
    \begin{cases}
    \ds \sqrt{\textup{id}-\partial_y^2}\partial_\tau v+\partial_yv+\alpha \partial_y^3v+\frac{3}{2}\varepsilon v\partial_yv =0,\\
            v(0,\cdot)=u_0
        \end{cases}
        \label{mon eq' Cauchy}
        \vspace{-0.2cm}
\end{equation}
has a unique local solution for a initial datum $u_0 \in H^s$ with $s\ges0$.

For this, we will notably need dispersive estimates introduced in \cite{melinand2024} (see also \cite{kenig1991}). In the following, we will note, for $T>0$, $\|\cdot\|_{L^\infty_TH^s_x} := \|\cdot\|_{(L^\infty([0,T]);H^s)}$ and $\|\cdot\|_{L^4_TL^\infty_x}:= \|\cdot\|_{(L^4([0,T]);L^\infty)}$. Before stating the local existence result, we prove a lemma coming from these estimates, which is a high frequency Strichartz estimate:

\begin{lem}
    Let $T>0, \ \alpha>0$, $g : y \ges0 \mapsto \ds\frac{y-\alpha y^3}{\sqrt{1+y^2}}$ and let $\chi$ be a $\mathcal{C}^\infty$-real function with compact support such that $\chi\big|_{[-1,1]}=1$ and $\chi\big|_{\R\setminus[-2,2]}=0$.\\
    For any $t\in[0,T]$, $u_0\in L^2$ and $v\in L^1([0,t];L^2)$, we have:
    \begin{align*}
        \|e^{-itg(\lvert D\rvert)}(1-\chi(\lvert D\rvert))u_0\|_{L^4_tL^\infty_x}&\les C\|u_0\|_{L^2},\\
        \left\lVert\int_0^t e^{i(\tau-t)g(\lvert D\rvert)}(1-\chi(\lvert D\rvert))\frac{\partial_x}{\sqrt{\textup{id}-\partial_x^2}}(v)(\tau,\cdot) \dd\tau \right\|_{L^4_tL^\infty_x} &\les C\|v\|_{L^1_tL^2_x}.
    \end{align*}
    \label{hf}
\end{lem}

\begin{dem}
    We are looking here for dispersive estimates of the kinds of the ones introduced in \cite[proposition 2.22]{melinand2024}. To check that we can use them, we first use \cite[lemma 2.9]{melinand2024} with here $l=2$, $\delta=1$ and $g : y \ges0 \mapsto \ds\frac{y-\alpha y^3}{\sqrt{1+y^2}}$ \Big(for a $\lambda>0$, we have well $\lvert g''(y)\rvert\ges\lambda$ for $y$ large enough since $g''(y)=\ds\frac{-y(2\alpha y^4+5\alpha y^2+6\alpha+3)}{(1+y^2)^\frac{5}{2}} \underset{y\to+\infty}{\sim}-2\alpha$\Big). This gives, for any $t\in[0,T]$:
    \[ \underset{x\in\R}{\textup{sup}}\left\lvert\int_\R e^{ix\xi}e^{itg(\lvert\xi\rvert)}(1-\chi(\lvert\xi\rvert))\dd\xi\right\rvert \les \frac{C}{\lvert t \rvert^\frac{1}{2}}.\]
    So we can use the first inequality of \cite[proposition 2.22]{melinand2024} which gives, for any $t\in[0,T]$: 
    \[\|e^{-itg(\lvert D\rvert)}(1-\chi(\lvert D\rvert))u_0\|_{L^4_tL^\infty_x}\les C\|u_0\|_{L^2}.\]
    We can also use the third inequality of this proposition with here $\gamma=0$, $\delta=1$, $\sigma=\ds\frac{1}{2}$, $q=4$, $r=+\infty$, $\Tilde{q}=+\infty$ and $\Tilde{r}=\ds\frac{1}{2}$ (such that $(q,r)$ and $(\Tilde{q},\Tilde{r})$ are $\ds\frac{1}{2}$-admissible in the sense of \cite{melinand2024}): for any $t\in[0,T]$,
    \begin{align*}
        \left\lVert\int_0^t e^{i(\tau-t)g(\lvert D\rvert)}(1-\chi(\lvert D\rvert))\frac{\partial_x}{\sqrt{\textup{id}-\partial_x^2}}(v)(\tau,\cdot) \dd\tau \right\|_{L^4_tL^\infty_x} &\les  C \left\| \frac{\partial_x}{\sqrt{\textup{id}-\partial_x^2}}(v)\right\|_{L^1_tL^2_x}
    \end{align*}
    with
    \[ \left\| \frac{\partial_x}{\sqrt{\textup{id}-\partial_x^2}}(v)\right\|_{L^2_x}^2 =\int_\R \left\lvert \frac{i\xi}{\sqrt{1+\xi^2}}\right\rvert^2|\widehat{v}(\xi)|^2\dd\xi \les \|\widehat{v}\|_{L^2_\xi}^2=\|v\|_{L^2_x}^2.\]
    Therefore, by integrating in time,
    \begin{align*}
        \left\lVert\int_0^t e^{i(\tau-t)g(\lvert D\rvert)}(1-\chi(\lvert D\rvert))\frac{\partial_x}{\sqrt{\textup{id}-\partial_x^2}}(v)(\tau,\cdot) \dd\tau \right\|_{L^4_tL^\infty_x} &\les C\|v\|_{L^1_tL^2_x}.
    \end{align*}
    \qed
\end{dem}
\bigskip

We also have a low frequency estimate by the Bernstein inequality (see \cite[lemma 2.1] {bahouri2011} for instance). %let $T>0, \ \alpha>0$, $g : y \ges0 \mapsto \ds\frac{y-\alpha y^3}{\sqrt{1+y^2}}$ and let $\chi$ be a $\mathcal{C}^\infty$-real function with compact support such that $\chi\big|_{[-1,1]}=1$ and $\chi\big|_{\R\setminus[-2,2]}=0$.\\
With the same notations, for any $t\in[0,T]$ and $v\in L^1([0,t];L^2)$, we have :
    \begin{align*}
        \left\lVert\int_0^t e^{i(\tau-t)g(\lvert D\rvert)}\chi(\lvert D\rvert)\frac{\partial_x}{\sqrt{\textup{id}-\partial_x^2}}(v)(\tau,\cdot) \dd\tau \right\|_{L^4_TL^\infty_x} \les C\left\|\int_0^t\|v(\tau,\cdot)\|_{L^2_x}\dd\tau\right\|_{L^4_T}.
    \end{align*}

%\begin{dem}
%    The assumptions on $\chi$ allow to use the Bernstein inequality (see for instance \cite[lemma 2.1]{bahouri2011}), which gives:
%    \begin{align*}
%    &\left\lVert\int_0^t e^{i(\tau-t)g(\lvert D\rvert)}\chi(\lvert D\rvert)\frac{\partial_x}{\sqrt{\textup{id}-\partial_x^2}}(v)(\tau,\cdot) \dd\tau \right\|_{L^4_TL^\infty_x}\\ 
%    &\les C\left\lVert\int_0^t \|\chi(\lvert D\rvert)e^{i(\tau-t)g(\lvert D\rvert)}\frac{\partial_x}{\sqrt{\textup{id}-\partial_x^2}}(v)(\tau,\cdot)\|_{L^2_x} \dd\tau \right\|_{L^4_T}
%    \les C\left\|\int_0^t\|v(\tau,\cdot)\|_{L^2_x}\dd\tau\right\|_{L^4_T}.
%    \vspace{-0.5cm}
%    \end{align*}
    %where the last term is finite since $\ds \left\|\int_0^t\|v(\tau,\cdot)\|_{L^2_x}\dd\tau\right\|_{L^4_T}\les T^\frac{1}{4}\|v\|_{L^1_tL^2_x}$ and by assumption, $v\in L^1([0,t];L^2)$.
%    \qed
%\end{dem}

Now, we state a first result of local existence for problem (\ref{mon eq' Cauchy}), where the existence time may depend on the parameter $\varepsilon$:

\begin{theo}\label{existence locale}
    Let $a>0$ and $b>0$ be such that $\ds\frac{a}{2}+b=\frac{1}{6}$, and $\varepsilon>0$.\\
    If $s \ges0$ and $u_0 \in H^s$ then there exists $T_1>0$ such that the Cauchy problem \textup{(\ref{mon eq' Cauchy})} has a unique solution $u \in L^\infty([0,T];H^s)\cap L^4([0,T];L^\infty)$.
\end{theo}

\begin{dem}
    Let $u_0 \in H^s$ with $s\ges 0$.\\
    Let us consider the Banach space $X_T^s := L^4([0,T];L^\infty)\cap L^\infty([0,T];H^s)$ for $T>0$ to be determined later, and its associated norm $\|\cdot\|_{X_T^s} := \textup{max}(\|\cdot\|_{L^4_TL^\infty_x},\|\cdot\|_{L^\infty_TH^s_x})$.\\
    To construct the function $\Phi$ to which we want to apply the Banach fixed-point theorem, we start by changing the way of writing the equation of problem (\ref{mon eq' Cauchy}) by dividing it formally by the operator $\sqrt{\textup{id}-\partial_y^2}$:
    \[ \partial_\tau v+\frac{\partial_y+\alpha\partial_y^3}{\sqrt{\textup{id}-\partial_y^2}}v+\frac{3\varepsilon}{4}\frac{\partial_y}{\sqrt{\textup{id}-\partial_y^2}}(v^2) =0. \]
    Therefore, using the Duhamel formula and the Fourier multiplier notation, we get, for any $t \in[0,T]$,
    \[ v(t,\cdot) = e^{-itg(\lvert D\rvert)}u_0 - \frac{3\varepsilon}{4}i\int_0^t e^{i(\tau-t)g(\lvert D\rvert)}\frac{\partial_y}{\sqrt{\textup{id}-\partial_y^2}}(v^2)(\tau,\cdot) \dd\tau \]
    where $g : y \ges0 \mapsto \ds\frac{y-\alpha y^3}{\sqrt{1+y^2}}$.
    We are thus led to prove that 
    \[ \Phi : v \in X_T^s \mapsto \Big(t \in [0,T] \mapsto e^{-itg(\lvert D\rvert)}u_0 - \frac{3\varepsilon}{4}i\int_0^t e^{i(\tau-t)g(\lvert D\rvert)}\frac{\partial_y}{\sqrt{\textup{id}-\partial_y^2}}(v^2)(\tau,\cdot) \dd\tau \Big)\] has a unique fixed point in $X_T^s$. Since $X_T^s$ is defined as the intersection of two normed vector spaces, we will prove that $\Phi(X_T^s) \subset X_T^s$ by considering the two norms separately.\bigskip

    1°) \textit{Estimates for the $L^\infty([0,T];H^s)$ norm:}\\
    We recall that $\|\cdot\|_{L^\infty_TH^s_x} := \|\cdot\|_{(L^\infty([0,T]);H^s)}$ and  $\|\cdot\|_{L^4_TL^\infty_x}:= \|\cdot\|_{(L^4([0,T]);L^\infty)}$.\\
    For any $t\in[0,T]$ and $v\in X_T^s$, the triangular inequality gives:
    \[ \lVert \Phi(v)(t) \rVert_{H^s} \les \lVert e^{-itg(\lvert D\rvert)}u_0\rVert_{H^s}+\frac{3\varepsilon}{4} \left\lVert\int_0^t e^{i(\tau-t)g(\lvert D\rvert)}\frac{\partial_y}{\sqrt{\textup{id}-\partial_y^2}}(v^2)(\tau,\cdot) \dd\tau \right\|_{H^s}.\]
    Since 
    \begin{align*}
    \|e^{-itg(\lvert D\rvert)}u_0\rVert_{H^s} = \|\langle \xi\rangle^se^{-itg(\lvert\xi\rvert)}\widehat{u_0}(\xi)\rVert_{L^2_\xi} %&= \left\|\langle \xi\rangle^se^{-it\frac{\lvert\xi\rvert-\alpha\lvert\xi\rvert^3}{\sqrt{1+\xi^2}}}\widehat{u_0}(\xi)\right\rVert_{L^2_\xi} 
    \les \|{u_0}\rVert_{H^s}
    \end{align*}
    and, from a product estimate (since $s\ges0)$,
    \begin{align*}
    \left\lVert\int_0^t e^{i(\tau-t)g(\lvert D\rvert)}\frac{\partial_y}{\sqrt{\textup{id}-\partial_y^2}}(v^2)(\tau,\cdot) \dd\tau \right\|_{H^s} %&\les \int_0^t\left\lVert e^{i(\tau-t)g(\lvert D\rvert)}\frac{\partial_x}{\sqrt{\textup{id}-\partial_x^2}}(u^2)(\tau,\cdot)  \right\|_{H^s}\dd\tau \\
    &\les \int_0^t\left\lVert \frac{\partial_y}{\sqrt{\textup{id}-\partial_y^2}}(v^2)(\tau,\cdot)  \right\|_{H^s}\dd\tau\\
    &\les \int_0^t C \|v(\tau,\cdot)\|_{L^\infty}\|v(\tau,\cdot)\|_{H^s}\dd\tau,
    \end{align*}
    %Furthermore,
    %\begin{align*}
    %\left\lVert \frac{\partial_x}{\sqrt{\textup{id}-\partial_x^2}}(u^2)  \right\|_{H^s}^2 &\les \int_\R \left\lvert\langle \xi \rangle^s\frac{i\xi}{\sqrt{1+\xi^2}}\widehat{u^2}(\xi)\right\rvert^2 \dd\xi \les\|u^2\|_{H^s_x}^2 \les C\|u\|_{L^\infty_x}^2\|u\|_{H^s_x}^2,
    %\end{align*}
    %where the last inequality is a tame product estimate in Sobolev spaces (true for $s \ges 0$).
    %Therefore,
    %\begin{align*}
    %\left\lVert\int_0^t e^{i(\tau-t)g(\lvert D\rvert)}\frac{\partial_x}{\sqrt{\textup{id}-\partial_x^2}}(u^2)(\tau,\cdot) \dd\tau \right\|_{H^s} &\les \int_0^t C \|u(\tau,\cdot)\|_{L^\infty}\|u(\tau,\cdot)\|_{H^s}\dd\tau
    %\end{align*}
    the Hölder inequality gives:
    \begin{align*}
    \left\lVert\int_0^t e^{i(\tau-t)g(\lvert D\rvert)}\frac{\partial_y}{\sqrt{\textup{id}-\partial_y^2}}(v^2)(\tau,\cdot) \dd\tau \right\|_{H^s} 
    &\les C\|v\|_{L^\infty_TH^s_x} t^\frac{3}{4} \Big(\int_0^t \|v(\tau,\cdot)\|_{L^\infty}^4\dd\tau\Big)^\frac{1}{4} \\
    &\les C t^\frac{3}{4}\|v\|_{L^\infty_TH^s_x}\|v\|_{L^4_TL^\infty_x}
    \end{align*}
    so
    \begin{align*}
        \left\lVert\int_0^t e^{i(\tau-t)g(\lvert D\rvert)}\frac{\partial_y}{\sqrt{\textup{id}-\partial_y^2}}(v^2)(\tau,\cdot) \dd\tau \right\|_{H^s} &\les CT^\frac{3}{4}\|v\|_{X_T^s}^2.
    \end{align*}
    This bound does not depend on the time so, by taking the $L^\infty$-norm in time on $[0,T]$, we eventually get:
    \[ \lVert \Phi(v) \rVert_{L^\infty_TH^s_x} \les \|u_0\|_{H^s} + C\varepsilon T^\frac{3}{4}\|v\|_{X_T^s}^2.\]

    2°) \textit{Estimates for the $L^4([0,T];L^\infty)$ norm:}\\
    The estimates are here harder to get. We will need to separate low and high frequencies. For this, as in the previous lemmas, we consider a $\mathcal{C}^\infty$-real function $\chi$ with compact support such that $\chi\big|_{[-1,1]}=1$ and $\chi\big|_{\R\setminus[-2,2]}=0$.\\
    Still for $v \in X_T^s$, we write $\Phi(v)=(1-\chi(\lvert D\rvert))\Phi(v)+\chi(\lvert D\rvert)\Phi(v)$ and we want to estimate $\|(1-\chi(\lvert D\rvert))\Phi(v)\|_{L^4_TL^\infty_x}$ and $\|\chi(\lvert D\rvert)\Phi(v)\|_{L^4_TL^\infty_x}$.\bigskip

    2°)a) \textit{High frequencies ($\lvert\xi\rvert\ges1)$:}\\
    To get high-frequency dispersive estimates, we use lemma \ref{hf} with here $u_0\in L^2$ and $v^2$ instead of $v$. It gives, for any $t\in [0,T]$:
    \begin{align*}
        \|e^{-itg(\lvert D\rvert)}(1-\chi(\lvert D\rvert))u_0\|_{L^4_tL^\infty_x}&\les C\|u_0\|_{H^s} \textup{ (because } s\ges0)
    \end{align*}
    and
    \begin{align*}
        \left\lVert\int_0^t e^{i(\tau-t)g(\lvert D\rvert)}(1-\chi(\lvert D\rvert))\frac{\partial_x}{\sqrt{\textup{id}-\partial_x^2}}(v^2)(\tau,\cdot) \dd\tau \right\|_{L^4_tL^\infty_x} &\les C\|v^2\|_{L^1_tL^2_x}.
    \end{align*}
    In addition,
    \begin{align*}
    \|v^2\|_{L^1_tL^2_x}%&=\int_0^t\|u^2(\tau,\cdot)\|_{L^2}\dd\tau\\
    &\les \int_0^t\|v(\tau,\cdot)\|_{L^\infty_x}\|v(\tau,\cdot)\|_{L^2}\dd\tau \\
    %&\les \|u\|_{L^\infty_tL^2_x}\int_0^t\|u(\tau,\cdot)\|_{L^\infty}\dd\tau\\
    &\les \|v\|_{L^\infty_tL^2_x} t^\frac{3}{4}\Big(\int_0^t\|v(\tau,\cdot)\|_{L^\infty}^4\dd\tau\Big)^\frac{1}{4} \textup{\ (by the Hölder inequality)}\\
    %&\les t^\frac{3}{4}\|u\|_{L^\infty_tH^s_x}\|u\|_{L^4_tL^\infty_x} \textup{\ (since} \ s\ges0)\\
    &\les T^\frac{3}{4}\|v\|_{X_T^s}^2.
    \end{align*}
    Since it is true for any $t\in[0,T]$, the sum of both estimates gives, for the high frequencies:
    \[ \|(1-\chi(\lvert D\rvert))\Phi(v)\|_{L^4_TL^\infty_x}\les C\|u_0\|_{H^s}+C\varepsilon T^\frac{3}{4}\|v\|_{X_T^s}^2.\]
    \bigskip

    2°)b) \textit{Low frequencies ($\lvert\xi\rvert\les1)$:}\\
    The Bernstein inequality gives, for any $t \in [0,T]$:
    \[\|e^{-itg(\lvert D\rvert)}\chi(\lvert D\rvert)u_0\|_{L^4_tL^\infty_x}\les C\|u_0\|_{L^4_tL^2_x} \les CT^\frac{1}{4}\|u_0\|_{L^2}\les CT^\frac{1}{4}\|u_0\|_{H^s},\]
    and
    \begin{align*}
    \left\lVert\int_0^t e^{i(\tau-t)g(\lvert D\rvert)}\chi(\lvert D\rvert)\frac{\partial_y}{\sqrt{\textup{id}-\partial_y^2}}(v^2)(\tau,\cdot) \dd\tau \right\|_{L^4_TL^\infty_x}
    &\les C\left\|\int_0^t\|v^2(\tau,\cdot)\|_{L^2}\dd\tau\right\|_{L^4_T}\\
    &\les C\left\|\int_0^t\|v(\tau,\cdot)\|_{L^2}\|v(\tau,\cdot)\|_{L^\infty}\dd\tau\right\|_{L^4_T}\\
    &\les C\|v\|_{L^4_TL^\infty_x}\|v\|_{L^\infty_TL^2_x}\|t^\frac{3}{4}\|_{L^4_T}\\
    &\les C\|v\|_{L^4_TL^\infty_x}\|v\|_{L^\infty_TH^s_x}T\\
    &\les CT\|v\|_{X_T^s}^2.
    \end{align*}
    Eventually, for the low frequencies, we get:
    \[ \|\chi(\lvert D\rvert)\Phi(v)\|_{L^4_TL^\infty_x}\les CT^\frac{1}{4}\|u_0\|_{H^s}+C\varepsilon T\|v\|_{X_T^s}^2.\]
    \bigskip

2°)c) \textit{Gathering the estimates:}\\
With the bounds got in 2°)a) and b) and the triangular inequality, we get, for any $v\in X_T^s$:
\[\|\Phi(v)\|_{L^4_T L^\infty_x}\les C(1+T^\frac{1}{4})\|u_0\|_{H^s}+C\varepsilon(T^\frac{3}{4}+T)\|v\|_{X_T^s}^2.\]
Using also the bound got in 1°), we have the final estimate:
\[\|\Phi(v)\|_{X_T^s}\les C(1+T^\frac{1}{4})\|u_0\|_{H^s}+C\varepsilon(T^\frac{3}{4}+T)\|v\|_{X_T^s}^2.\]
This proves that $\Phi : X_T^s \to X_T^s$.

\bigskip
It remains to prove that $\Phi$ is a contraction mapping and to determine which values of $T>0$ we can take. For this, we will use the same estimates as before but we need to be more accurate about the space we consider: let $R>0$ and $B_R:=\{u\in X_T^s, \ \|u\|_{X_T^s}\les R\}.$

Let $u\in B_R$ and $v\in B_R$. For any $t\in [0,T]$, we compute
\begin{align*}
    (\Phi(u)-\Phi(v))(t)&=\frac{-3\varepsilon}{4}i\int_0^t e^{i(\tau-t)g(\lvert D\rvert)}\frac{\partial_y}{\sqrt{\textup{id}-\partial^2_y}}(u^2-v^2)(\tau,\cdot)\dd\tau\\
    &=\frac{-3\varepsilon}{4}i\int_0^t e^{i(\tau-t)g(\lvert D\rvert)}\frac{\partial_y}{\sqrt{\textup{id}-\partial^2_y}}\big((u-v)(u+v)\big)(\tau,\cdot)\dd\tau.
\end{align*}

First,
\begin{align*}
    \left\|\frac{\partial_x}{\sqrt{\textup{id}-\partial^2_x}}\big((u-v)(u+v)\big)\right\|_{H^s_x}&\les\|(u-v)(u+v)\|_{H^s_x}\\
    &\les C\big(\|u-v\|_{L^\infty_x}\|u+v\|_{H^s_x}+\|u+v\|_{L^\infty}\|u-v\|_{H^s}\big)
\end{align*}
so, by integrating in time and using Hölder inequality exactly as before, we get:
\begin{align*}
    \|\Phi(u)-\Phi(v)\|_{L^\infty_TH^s_x}&\les C\varepsilon\int_0^T\Big(\|u(\tau,\cdot)-v(\tau,\cdot)\|_{L^\infty}\|u(\tau,\cdot)+v(\tau,\cdot)\|_{H^s}\\
    &\ \ \ \ \ \ \ \ \ \ \ \ \ \ \ +\|u(\tau,\cdot)+v(\tau,\cdot)\|_{L^\infty}\|u(\tau,\cdot)-v(\tau,\cdot)\|_{H^s}\Big)\dd\tau\\
    &\les C\varepsilon\Big(\|u+v\|_{L^\infty_TH^s_x}\int_0^T\|u(\tau,\cdot)-v(\tau,\cdot)\|_{L^\infty}\dd\tau\\
    &\ \ \ \ \ \ \ \ \ +\|u-v\|_{L^\infty_TH^s_x}\int_0^T\|u(\tau,\cdot)+v(\tau,\cdot)\|_{L^\infty}\dd\tau\Big)\\
    &\les C\varepsilon\big(\|u+v\|_{X_T^s} T^\frac{3}{4}\|u-v\|_{L^4_TL^\infty_x}+\|u-v\|_{X_T^s} T^\frac{3}{4}\|u+v\|_{L^4_TL^\infty_x}\big)\\
    &\les C\varepsilon T^\frac{3}{4}\|u+v\|_{X_T^s}\|u-v\|_{X_T^s}.
\end{align*}

Second, for the other norm and the high frequencies, we use lemma \ref{hf} and the arguments introduced in 2°)a): for any $t\in[0,T]$,
\begin{align*}
    \left\lVert\int_0^t e^{i(\tau-t)g(\lvert D\rvert)}(1-\chi(\lvert D\rvert))\frac{\partial_y}{\sqrt{\textup{id}-\partial_y^2}}(u^2-v^2)(\tau,\cdot) \dd\tau \right\|_{L^4_tL^\infty_x} &\les  C \left\| u^2-v^2\right\|_{L^1_TL^2_x}\\
    %&=C\|(u-v)(u+v)\|_{L^1_TL^2_x}\\
    &=C\int_0^T\|(u-v)(u+v)\|_{L^2_x}\\
    %&\les CT^\frac{3}{4}\|u\!-\!v\|_{L^4_TL^\infty_x}\|u\!+\!v\|_{L^\infty_TH^s_x}\\
    &\les CT^\frac{3}{4}\|u-v\|_{X_T^s}\|u+v\|_{X_T^s}.
\end{align*}
Therefore, 
\[ \|(1-\chi(\lvert D\rvert))(\Phi(u)-\Phi(v))\|_{L^4_TL^\infty_x}\les C\varepsilon T^\frac{3}{4}\|u-v\|_{X_T^s}\|u+v\|_{X_T^s}.\]

Thirdly and lastly, for the low frequencies, the same arguments as in 2°)b) give:
\begin{align*}
    \left\lVert\int_0^t e^{i(\tau-t)g(\lvert D\rvert)}\chi(\lvert D\rvert)\frac{\partial_y}{\sqrt{\textup{id}-\partial_y^2}}(u^2-v^2)(\tau,\cdot) \dd\tau \right\|_{L^4_TL^\infty_x} 
    &\les CT\|u-v\|_{X_T^s}\|u+v\|_{X_T^s}
\end{align*}
so\[ \|\chi(\lvert D\rvert)(\Phi(u)-\Phi(v))\|_{L^4_TL^\infty_x}\les C\varepsilon T\|u-v\|_{X_T^s}\|u+v\|_{X_T^s}.\]
Since we are here interesting in proving local existence, we can assume that $T<1$ so that $T<T^\frac{3}{4}$. Therefore,
\[ \|\chi(\lvert D\rvert)(\Phi(u)-\Phi(v))\|_{L^4_TL^\infty_x}\les C\varepsilon T^\frac{3}{4}\|u-v\|_{X_T^s}\|u+v\|_{X_T^s}.\]

Gathering the three previous estimates, we finally get:
\begin{align*}
    \|\Phi(u)-\Phi(v)\|_{X_T^s}&\les C\varepsilon T^\frac{3}{4}\|u-v\|_{X_T^s}\|u+v\|_{X_T^s}\\
    &\les C\varepsilon T^\frac{3}{4}(\|u\|_{X_T^s}+\|v\|_{X_T^s})\|u-v\|_{X_T^s}\\
    &\les C\varepsilon T^\frac{3}{4}(R+R)\|u-v\|_{X_T^s}\ (\textup{since } u \in B_R \textup{ and } v \in B_R)\\
    \textup{so } \|\Phi(u)-\Phi(v)\|_{X_T^s} &\les \frac{1}{2}\|u-v\|_{X_T^s} \textup{\ if } T<\textup{min}\Big(1,\Big(\frac{1}{4C\varepsilon R}\Big)^\frac{4}{3}\Big).
\end{align*}
It only remains to choose $R>0$ such that $\Phi : B_R\to B_R$. We have seen that, for any $u\in X_T^s$ (so also for $u\in B_R$),
\[\|\Phi(u)\|_{X_T^s}\les C\big((1+T^\frac{1}{4})\|u_0\|_{H^s}+\varepsilon(T^\frac{3}{4}+T)\|u\|_{X_T^s}^2\big).\]
So, for $u\in B_R$, 
\[\|\Phi(u)\|_{X_T^s}\les C\big((1+T^\frac{1}{4})\|u_0\|_{H^s}+\varepsilon(T^\frac{3}{4}+T)R^2\big).\]
Hence, to get that $\Phi(B_R)\subset B_R$, it is sufficient to have: 
\[C\big((1+T^\frac{1}{4})\|u_0\|_{H^s}+\varepsilon(T^\frac{3}{4}+T)R^2\big)\les R.
\vspace{-0.2cm}\]
We can for instance take $R:=2C\|u_0\|_{H^s}$ %. Indeed, the inequality becomes then:
%\begin{align*}
%    C(1+T^\frac{1}{4})\|u_0\|_{H^s}+4C^3\varepsilon(T^\frac{3}{4}+T)\|u_0\|_{H^s}^2&\les 2C\|u_0\|_{H^s}\\
%    \Leftrightarrow \ \ \ 1+T^\frac{1}{4}+4\varepsilon(T^\frac{3}{4}+T)C^2\|u_0\|_{H^s}&\les2 \textup{ \ (since } u_0\neq0) \\
%    \Leftrightarrow \ \ \ \ \ \ \ \ T^\frac{1}{4}+4\varepsilon(T^\frac{3}{4}+T)C^2\|u_0\|_{H^s}&\les1, \textup{ which is true for } T \textup{ small}.
%\end{align*}
%Therefore, taking $R:=2C\|u_0\|_{H^s}$
and $T>0$ such that $\ds T<\textup{min}\Big(1,\Big(\frac{1}{4C\varepsilon R}\Big)^\frac{4}{3}\Big)$ and $T^\frac{1}{4}+4\varepsilon(T^\frac{3}{4}+T)C^2\|u_0\|_{H^s} \les1$, which allows to use the Banach fixed-point theorem: $\Phi$ has only one fixed point in $B_R$. Hence we can conclude with $T_1:=T$: the Cauchy problem (\ref{mon eq' Cauchy}) has a unique solution $u \in L^\infty([0,T_1];H^s)\cap L^4([0,T_1];L^\infty)$.
\qed
\end{dem}
\bigskip

%This first existence result is already good but not enough to fully justify the derivation made in the first part since it requires to have a unique solution of the non-modified problem (\ref{mon eq Cauchy}) and with an existence time which does not depend on the parameter $\mu$. Before proving this in the fifth section, we complete the study of the modified problem (\ref{mon eq' Cauchy}) in the next part. 
Thus, we have got the existence of a local solution of (\ref{mon eq' Cauchy}) for any initial datum in $H^s$ with $s\ges 0$. However, to have global existence, we will need a little bit more regularity.

\subsection{Global existence}

\ \ \ \ We establish here the existence of a unique global solution of (\ref{mon eq' Cauchy}) for some values of $s\ges0$. We first introduce a global existence result in $H^\frac{1}{2}$. 

For this, it is crucial to note that there is conservation of the $H^\frac{1}{2}$-norm: if $v$ is solution of problem \textup{(\ref{mon eq' Cauchy})} with $u_0\in H^\frac{1}{2}$ then for any $\tau \in [0,T]$, $\|v(\tau,\cdot)\|_{H^\frac{1}{2}}=\|u_0\|_{H^\frac{1}{2}}$. Indeed, for $v$ the local solution of problem (\ref{mon eq' Cauchy}) given by theorem \ref{existence locale}, we can regularize (we do no make it here) and next multiply equation (\ref{mon eq'}) by $v$ and integrate over $\R$:
\[\int_\R v\sqrt{\textup{id}-\partial_y^2}\partial_\tau v+\int_\R\alpha v\partial_y^3v+\int_\R v\partial_yv+\frac{3\varepsilon}{2}\int_\R v^2\partial_yv=0.\]
We integrate by parts the second term:
\[\frac{\dd}{\dd \tau}\Big(\int_\R(\textup{id}-\partial_y^2)^\frac{1}{2}vv\Big)-\alpha\int_\R \partial_yv\partial_y^2v+0+0=0.\]
So it remains: $\ds \frac{\dd}{\dd \tau}\Big(\|v\|_{H^\frac{1}{2}_x}^2\Big)=0$, this is why $\|v(\tau,\cdot)\|_{H^\frac{1}{2}}=\|u_0\|_{H^\frac{1}{2}}$ for any $\tau \in [0,T]$.

\begin{theo}\label{existence globale 1/2}
    If $u_0\in H^\frac{1}{2}$ then problem \textup{(\ref{mon eq' Cauchy})} admits a unique global solution, which is bounded in $H^\frac{1}{2}$.
\end{theo}

\begin{dem}
    We use a continuity argument with the local existence result \ref{existence locale}. We have seen that problem (\ref{mon eq' Cauchy}) admits a unique solution $v$ with $v(0,\cdot)=u_0\in H^\frac{1}{2}$ on an interval $[0,T]$ with $T>0$. We can next consider the same problem of unknown $\Tilde{v}$ but with the initial condition $\Tilde{v}\big(\frac{T}{2},\cdot\big)=v\big(\frac{T}{2},\cdot\big)$ (constructed before). Then the same theorem \ref{existence locale} gives that there exists a unique such solution $\Tilde{v}$ on an interval $\big[\frac{T}{2},\frac{T}{2}+T\big]$. Hence, by uniqueness of the solution of (\ref{mon eq'}), $\Tilde{v}=v$ on $\big[\frac{T}{2},T\big]$. Since $\|v\|_{H^\frac{1}{2}_x}$ is constant (for $v$ solution), we get likewise that there is a unique solution on $\big[\frac{T}{2},\frac{3T}{2}\big]$ and we iterate this procedure so that, by continuity, we get a unique global solution $v$ of problem (\ref{mon eq' Cauchy}). \qed
\end{dem}
\bigskip

There is actually global existence for $u_0 \in H^s$ for any $s\ges \ds\frac{1}{2}$. To see it for $s>\ds\frac{1}{2}$, we need an energy estimate. Since the previous change of variable made to obtain equation (\ref{mon eq'}) was depending on $\mu$, this estimate will not be uniform with the parameter, contrary to the estimate of proposition \ref{estimée2}.

\begin{pro}\label{estimée}
    For any $\ds s>\frac{1}{2}$, if $v\in H^s$ solves \textup{(\ref{mon eq'})} then $\ds\frac{\dd}{\dd \tau}\Big(\|v\|_{H^s_x}^2\Big)\les C\varepsilon\|v\|_{L^\infty_x}\|v\|_{H^s_x}^2$.
\end{pro}

\begin{dem}
    Let $s>\ds\frac{1}{2}$ and $v\in H^s$ be a solution of (\ref{mon eq'}):
    \[ \partial_\tau v+\frac{\partial_y+\alpha\partial_y^3}{\sqrt{\textup{id}-\partial_y^2}}v+\frac{3\varepsilon}{4}\frac{\partial_y}{\sqrt{\textup{id}-\partial_y^2}}(v^2) =0. \]
    Since $s>\ds\frac{1}{2}$, the Sobolev injection gives that $v\in L^\infty$.
    As in the proof of proposition \ref{ecart}, we apply $\langle D\rangle^s$ to the previous equation and multiply it by $\langle D\rangle^sv$ before integrating over $\R$ to get:
    \begin{equation}
       \int_\R \partial_\tau \langle D\rangle^sv\langle D\rangle^sv+\int_\R\frac{\partial_y+\alpha\partial_y^3}{\sqrt{\textup{id}-\partial_y^2}}(\langle D\rangle^sv)\langle D\rangle^sv+\frac{3\varepsilon}{4}\int_\R\frac{\partial_y}{\sqrt{\textup{id}-\partial_y^2}}(\langle D\rangle^sv^2)\langle D\rangle^sv =0
       \label{eq*}
    \end{equation}
    with 
    \begin{align*}
        \int_\R \partial_\tau\langle D\rangle^sv\langle D\rangle^sv&=\frac{1}{2}\frac{\dd}{\dd \tau}\Big(\|v\|_{H^s_x}^2\Big),
    \end{align*}
    \vspace{-0.2cm}
    \begin{align*}
        \int_\R\frac{\partial_y+\alpha\partial_y^3}{\sqrt{\textup{id}-\partial_y^2}}(\langle D\rangle^sv)\langle D\rangle^sv&=0 \ \ \textup{ (by antisymmetry)},
    \end{align*}
    and we estimate the last term by the Cauchy-Schwarz inequality:
    \begin{align*}
        \left\lvert \int_\R\frac{\partial_y}{\sqrt{\textup{id}-\partial_y^2}}(\langle D\rangle^sv^2)\langle D\rangle^sv\right\rvert&\les\left\|\langle D\rangle^s\frac{\partial_y}{\sqrt{\textup{id}-\partial_y^2}}(v^2)\right\|_{L^2_x}\|\langle D\rangle^sv\|_{L^2_x}\\
        &=\left\|\frac{\partial_y}{\sqrt{\textup{id}-\partial_y^2}}(v^2)\right\|_{H^s_x}\|v\|_{H^s_x},
    \end{align*}
    with, recalling that $\mathcal{F}$ is the Fourier transform,
    \begin{align*}
        \left\|\frac{\partial_y}{\sqrt{\textup{id}-\partial_y^2}}(v^2)\right\|_{H^s_x}^2%&=\int_\R\langle\xi\rangle^{2s}\Bigg(\mathcal{F}\Big(\frac{\partial_x}{\sqrt{\textup{id}-\partial_x^2}}(u^2)\Big)(\xi)\Bigg)^2\dd\xi\\ 
        &=\int_\R\langle\xi\rangle^{2s}\Big(\frac{\lvert\xi\rvert}{\sqrt{1+\xi^2}}\Big)^2\widehat{v^2}(\xi)^2\dd\xi\\
        %&\les \left\|\frac{\lvert\xi\rvert}{\sqrt{1+\xi^2}}\right\|_{L^\infty_\xi}\int_\R\langle\xi\rangle^{2s}\widehat{u^2}(\xi)^2\dd\xi\\
        &\les\|v^2\|_{H^s_x}\\
        &\les C\|v\|_{L^\infty_x}\|v\|_{H^s_x} \textup{ (by tame product estimates in Sobolev spaces)}.
    \end{align*}
    Hence, 
     \begin{align*}
        \left\lvert \int_\R\frac{\partial_y}{\sqrt{\textup{id}-\partial_y^2}}(\langle D\rangle^sv^2)\langle D\rangle^sv\right\rvert&\les C\|v\|_{H^s_x}^2\|v\|_{L^\infty_x}.
    \end{align*}
    Eventually, coming back to (\ref{eq*}), we get: $\ds\left\lvert \frac{1}{2}\frac{\dd}{\dd \tau}\Big(\|v\|_{H^s_x}^2\Big) \right\rvert\les C\varepsilon\|v\|_{H^s_x}^2\|v\|_{L^\infty_x}$\\
    so $\ds\frac{\dd}{\dd \tau}\Big(\|v\|_{H^s_x}^2\Big)\les C\varepsilon\|v\|_{L^\infty_x}\|v\|_{H^s_x}^2$. \qed
\end{dem}
\bigskip

This energy estimate allows to get the following blow-up criterium:

\begin{pro}\label{critère d'explosion}
    Let $s>\ds\frac{1}{2}$ and $u_0\in H^s$.\\
    There exists $T^* \in (0,+\infty]$ such that the problem \textup{(\ref{mon eq' Cauchy})} has a unique maximal solution $v\in L^\infty([0,T^*);H^s)$.\\
    Moreover, if $T^*<+\infty$ then $\underset{t\in[0,T^*)}{\textup{sup}}\|v(t,\cdot)\|_{L^\infty}=+\infty$.
\end{pro}

\begin{dem}
    We have already seen in theorem \ref{existence locale} that problem (\ref{mon eq' Cauchy}) has a unique local solution so we are only led to prove the last part of the proposition.
    
    We assume that $T^*:=\textup{sup}\big(\big\{T>0, \ \exists v\in L^\infty([0,T];H^s) \textup{ solution of } (\ref{mon eq' Cauchy})\big\}\big)<+\infty$.\\
    By contradiction, we assume that there exists a finite $M>0$ such that $\underset{t\in[0,T^*)}{\textup{sup}}\|v(t,\cdot)\|_{L^\infty}\les M$. By proposition \ref{estimée}, we get the existence of a finite $M_0>0$ such that $\underset{t\in[0,T^*)}{\textup{sup}}\|v(t,\cdot)\|_{H^s}\les M_0$. Indeed, it gives:
    \begin{align*}
        \frac{\dd}{\dd \tau}\Big(\|v\|_{H^s_x}^2\Big)\les C\varepsilon M\|v\|_{H^s_x}^2
    \end{align*}
    so, by Grönwall lemma,
    \begin{align*}
        \|v\|_{H^s_x}^2\les\|u_0\|_{H^s}^2\textup{exp}\Big(\int_0^tC\varepsilon M\Big)\les \|u_0\|_{H^s}^2e^{CT^*\varepsilon M}
    \end{align*}
    so we can take $M_0:=\|u_0\|_{H^s}^2e^{\frac{1}{2}CT^*\varepsilon M}$.
    
    Let us prove now that, in this case, we can extend $v$ beyond $T^*$.In the proof of theorem \ref{existence locale} , we have already seen that, for any $t \in[0,T]$,
    \[ v(t,\cdot) = e^{-itg(\lvert D\rvert)}u_0 - \frac{3\varepsilon}{4}i\int_0^t e^{i(\tau-t)g(\lvert D\rvert)}\frac{\partial_y}{\sqrt{\textup{id}-\partial_y^2}}(v^2)(\tau,\cdot) \dd\tau \]
    with $e^{-itg(\lvert D\rvert)}u_0 \underset{t\to T^*}{\longrightarrow}e^{-iT^*g(\lvert D\rvert)}u_0$ in $H^s$.
    
    Next, let us define $F(t):=\ds\int_0^t e^{i\tau g(\lvert D\rvert)}\frac{\partial_y}{\sqrt{\textup{id}-\partial_y^2}}(v^2)(\tau,\cdot) \dd\tau$.
    
    If $F(t)$ has a limit as $t\to T^*$ in $H^s$, written $F(T^*)$, then:
    \[ e^{-itg(\lvert D\rvert)}F(t)-e^{-iT^*g(\lvert D\rvert)}F(T^*) = e^{-itg(\lvert D\rvert)}(F(t)-F(T^*))+(e^{-itg(\lvert D\rvert)}+e^{-iT^*g(\lvert D\rvert)})F(T^*) \]
    with 
    \[ \|e^{-itg(\lvert D\rvert)}(F(t)-F(T^*))\|_{H^s_x}\les \|F(t)-F(T^*)\|_{H^s_x}\underset{t\to T^*}{\longrightarrow} 0\]
    and 
     \[ \|(e^{-itg(\lvert D\rvert)}+e^{-iT^*g(\lvert D\rvert)})F(T^*)\|_{H^s_x}\underset{t\to T^*}{\longrightarrow} 0\]
     so $e^{-itg(\lvert D\rvert)}F(t)\underset{t\to T^*}{\longrightarrow}e^{-iT^*g(\lvert D\rvert)}F(T^*)$ in $H^s$.
     Therefore, 
     \[ u(t,\cdot) \underset{t\to T^*}{\longrightarrow} e^{-iT^*g(\lvert D\rvert)}u_0 - \frac{3\varepsilon}{4}i e^{iT^*g(\lvert D\rvert)}F(T^*). \]
     To justify what we wrote, we need to prove that $F$ has a limit in $H^s$ when $t\to T^*$. For this, we use the Cauchy criterium. Let $0\les t_1\les t_2 <T^*$. We have:
     \begin{align*}
         \|F(t_2)-F(t_1)\|_{H^s}&\les \int_{t_1}^{t_2}\|e^{i\tau g(\lvert D\rvert)}\frac{\partial_y}{\sqrt{\textup{id}-\partial_y^2}}(v^2)(\tau,\cdot)\|_{H^s}\dd\tau \\
         &\les \int_{t_1}^{t_2} \|v^2\|_{H^s_x} \\
         &\les \int_{t_1}^{t_2}C\|v\|_{L^\infty_x}\|v\|_{H^s_x} \ \ \textup{ (by a tame product estimate)}\\
         %&\les \int_{t_1}^{t_2}CM_0M \ \ \textup{ (by assumption)}\\
         &\les CM_0M(t_2-t_1) \underset{t_1\to t_2}{\longrightarrow}0.
     \end{align*}
     Since $H^s$ is a Banach space, we get that $F$ has well a limit, written $F(T^*)$, in $H^s$ when $t\to T^*$.

     Eventually, $v(t)\underset{t\to T^*}{\longrightarrow} v_*$ where $v_*$ solves the Cauchy problem:
     \begin{equation*}
        \begin{cases}
            \sqrt{\textup{id}-\partial_y^2}\partial_\tau v+\partial_yv+\alpha\partial_y^3v+\ds\frac{3}{2}\varepsilon v\partial_yv =0,\\
            v(T^*,\cdot)=v_*.
        \end{cases}
    \end{equation*}
    
    So we have extended the solution $v$ of problem (\ref{mon eq' Cauchy}) to an interval $[T^*,T^*+T_M]$ with $T_M>0$ (using theorem \ref{existence locale}), which is in contradiction with the definition of $T^*$. Therefore, $\underset{t\in[0,T^*)}{\textup{sup}}\|v(t,\cdot)\|_{H^s}=+\infty$ if $T^*<+\infty$. \qed
\end{dem}
\bigskip

This leads to the global existence for $\ds s>\frac{1}{2}$:
\begin{theo}
    For any $s>\ds\frac{1}{2}$ and $u_0\in H^s$, \textup{(\ref{mon eq' Cauchy})} admits a unique global solution.
    \label{existence globale2}
\end{theo}

\begin{dem}
    Let $s>\ds\frac{1}{2}$ and $v$ be the unique local solution of (\ref{mon eq' Cauchy}).
    %First, we assume that $u_0\in H^{s+3}$ so that, by equation (\ref{mon eq}) (where a third space derivative appears), $\partial_tu$ is continuous in time and has values in $H^s$.
    
    To get the result, we draw inspiration from \cite{ponce1991} and use the Brézis-Gallouët inequality (see \cite[corollary 5]{brezis1980} for a proof) which states that, for any $s>\ds\frac{1}{2}$, there exists $C>0$ such that, for any $f\in H^s$,
    \[ \|f\|_{L^\infty}\les C\big(1+\|f\|_{H^\frac{1}{2}}\sqrt{\textup{log}(2+\|f\|_{H^s})}\big).\]
    Since the $H^\frac{1}{2}$-norm of $u$ is conserved, this inequality gives that, for any $t\in[0,T]$:
    \[\|v(t,\cdot)\|_{L^\infty}\les C\big(1+\|u_0\|_{H^\frac{1}{2}}\sqrt{\textup{log}(2+\|v(t,\cdot)\|_{H^s})}\big).\]
    Therefore, with the estimate \ref{estimée}, we have:
    \[\frac{\dd}{\dd \tau}\Big(\|v(t,\cdot)\|_{H^s}^2\Big)\les C\varepsilon\Big(1+\|u_0\|_{H^\frac{1}{2}}\sqrt{\textup{log}(2+\|v(t,\cdot)\|_{H^s})}\Big)\|v(t,\cdot)\|_{H^s}^2.\]
    Still for $t\in[0,T]$, let now $E(t):=\|v(t,\cdot)\|_{H^s}^2$.
    If $E(t)=0$ then the unique local solution of (\ref{mon eq' Cauchy}) is zero which is a global solution. Therefore, we can assume next that $E(t)>0$.\\
    With  this definition, the previous inequality becomes:
    \[E'(t)\les C\varepsilon\Big(1+\|u_0\|_{H^\frac{1}{2}}\sqrt{\textup{log}\big(2+\sqrt{E(t)}\big)}\Big)E(t).\]
    Then, to get an estimate for $E(t)$, we consider $y(t):=\textup{log}(2+\sqrt{E(t)})$, which is differentiable with, for $t\in[0;T]$: 
    \begin{align*}
        y'(t)&=\frac{E'(t)}{2\sqrt{E(t)}(2+\sqrt{E(t)})}\\
        &\les C\varepsilon\Big(1+\|u_0\|_{H^\frac{1}{2}}\sqrt{\textup{log}(2+\sqrt{E(t)})}\Big)\frac{\sqrt{E(t)}}{2+\sqrt{E(t)}}\\
        y'(t)&\les C\varepsilon\Big(1+\|u_0\|_{H^\frac{1}{2}}\sqrt{y(t)}\Big).
    \end{align*}
    %Let us consider the case of equality: let $z$ be a solution of 
    %$z'(t)= C\varepsilon\Big(1+\|u_0\|_{H^\frac{1}{2}}\sqrt{z(t)}\Big)$.\\
    %For $w:=\sqrt{z}$, we have, for any $t\in [0,T]$, 
    %\begin{align*}
     %   w'(t)=\frac{z'(t)}{2\sqrt{z(t)}}=\frac{C\varepsilon(1+\|u_0\|_{H^\frac{1}{2}}w(t))}{2w(t)}\underset{w(t)\to+\infty}{\sim}\frac{C\varepsilon\|u_0\|_{H^\frac{1}{2}}}{2}
    %\end{align*}
    %with $w(t)\underset{t\to+\infty}{\longrightarrow}+\infty$ (we can for instance see it by solving explicitly the equation solved by $w$) so, in particular, for $t$ large enough, $w(t)\les C\varepsilon t$ so $z(t)\les C\varepsilon^2t^2$.\\
    %Moreover, $y(t)\les z(t)$ so $\textup{log}(2+\sqrt{E(t)})\les z(t)\les C\varepsilon^2t^2$ so $E(t)\les e^{C\varepsilon^2t^2}-2\les e^{C\varepsilon^2t^2}$.
    Therefore, $\textup{log}(2+\sqrt{E(t)})\les C\varepsilon^2t^2$ so 
    \begin{align*}
        \|v(t,\cdot)\|_{H^s}^2=:E(t)\les e^{C\varepsilon^2t^2}-2\les e^{C\varepsilon^2t^2}
    \end{align*}
    %This allows us to conclude in the case $u_0\in H^{s+3}$: for any $t>0$, 
    %\[E(t):=\|u(t,\cdot)\|_{H^s}^2\les e^{C\varepsilon^2t^2}\]
    which is finite so there cannot exist a maximal existence time $T^*>0$ which is such that $\underset{t\in[0,T^*)}{\textup{sup}}\|v(t,\cdot)\|_{H^s}=+\infty$. Thus, by the blow-up criterium \ref{critère d'explosion}, $T^*=+\infty$ necessarily here, so the solution of problem (\ref{mon eq' Cauchy}) is global.    \qed
    \end{dem}
\bigskip

\begin{rq}
    By making the inverse change of variable, we can go back to the Cauchy problem (\ref{mon eq Cauchy}), which admits therefore a global solution too.
\end{rq}

\bigskip
\bigskip

\section{Existence of solitons of speeds greater than 1}

\ \ \ \ In this last section, we are interesting in the study of existence of solitons of  \begin{equation}
    \sqrt{\textup{id}-\partial_x^2}\partial_tu+\partial_xu+\partial_x^3u+ u\partial_xu =0
    \label{mon eq sans param}
\end{equation}
and their positivity. Solitons are travelling-wave solutions which have constant shape and speed, that is solutions of equation (\ref{mon eq sans param}) of the form $u(t,x)=v(x-ct)$ with speed $c\in\R$ and a profile $v$. It is known that the Korteweg-de Vries equation admits solitons of positive speed (see \cite{korteweg1895}), and the behaviour of equation (\ref{mon eq sans param}) in high frequencies of a Schrödinger-type will lead to a non-local elliptic equation as described in what follows, so it is natural to study the existence of such solutions.

If $u$ is solution of (\ref{mon eq sans param}) then the profile $v$ is solution of:
\begin{equation*}
    -c\sqrt{\textup{id}-\partial_x^2}v'+v'+v'''+vv'=0.
\end{equation*}
Since a soliton and its derivatives vanish at infinity, by integrating over $\R$, we get:
\begin{equation}
     -c\sqrt{\textup{id}-\partial_x^2}v+v+v''+\frac{1}{2}v^2=0.
     \label{eq TWc}
\end{equation}

\subsection{Possible speeds of the solitons}

\ \ \ \ \ To begin, we determine for which speeds of solitons $c\in\R$, there are no solitons. For this, we begin by getting a Pohozaev identity regarding equation (\ref{eq TWc}).

\begin{pro}
    If $v$ is solution of \textup{(\ref{eq TWc})} then it satisfies the following Pohozaev identity:
    \begin{equation}
    c\int_\R v\Big(\frac{3}{\sqrt{\textup{id}-\partial_x^2}}v-2\sqrt{\textup{id}-\partial_x^2}v\Big)=\int_\R v^2+5\int_\R (v')^2.
    \label{Pohozaev}
\end{equation}
\end{pro}

\begin{dem}
    Let $v$ be a solution of (\ref{eq TWc}).
    
First, we multiply (\ref{eq TWc}) by $v$ and we integrate over $\R$:
\begin{equation*}
    -c\int_\R v\sqrt{\textup{id}-\partial_x^2}v+\int_\R v^2+\int_\R vv''+\frac{1}{2}\int_\R v^3=0.
\end{equation*}
Integrating by parts the third term, we get
\begin{equation}
    -c\int_\R v\sqrt{\textup{id}-\partial_x^2}v+\int_\R v^2-\int_\R (v')^2+\frac{1}{2}\int_\R v^3=0.
    \label{Poho1}
\end{equation}

Second, we multiply (\ref{eq TWc}) by $xv'(x)$ and we integrate over $\R$:
\begin{equation*}
    -c\int_\R xv'(x)\sqrt{\textup{id}-\partial_x^2}v(x)\dd x +\int_\R xv'(x)v(x)\dd x+\int_\R xv'(x)v''(x)\dd x+\frac{1}{2}\int_\R xv'(x)v^2(x)\dd x=0.
\end{equation*}

We compute each term of this expression separately. For the first one, we use the definition of the operator with the Fourier transform and the Plancherel formula:
\begin{align*}
    \int_\R xv'(x)\sqrt{\textup{id}-\partial_x^2}v(x)\dd x = \int_\R \widehat{xv'(x)}(\xi)\sqrt{1+\xi^2}\ \overline{\hat{v}(\xi)}\dd\xi.
\end{align*}
For any $\xi\in\R$,
\begin{align*}
    \widehat{xv'(x)}(\xi)%=i\partial_\xi(\widehat{v'})(\xi)=i\partial_\xi(i\xi\hat{v}(\xi))
    =-\hat{v}(\xi)-\xi\partial_\xi\hat{v}(\xi),
\end{align*}
so that
\begin{align*}
    \int_\R xv'(x)\sqrt{\textup{id}-\partial_x^2}v(x)\dd x %&= \int_\R \big(-\hat{v}(\xi)-\xi\partial_\xi\hat{v}(\xi)\big)\sqrt{1+\xi^2}\ \overline{\hat{v}(\xi)}\dd\xi\\
    &=-\int_\R\hat{v}(\xi)\sqrt{1+\xi^2}\ \overline{\hat{v}(\xi)}\dd\xi -\frac{1}{2}\int_\R\xi\sqrt{1+\xi^2}\partial_\xi\big(|\hat{v}(\xi)|^2\big)\dd\xi \\
    &= -\int_\R\hat{v}(\xi)\sqrt{1+\xi^2}\ \overline{\hat{v}(\xi)}\dd\xi +\frac{1}{2}\int_\R\partial_\xi\big(\xi\sqrt{1+\xi^2}\big)|\hat{v}(\xi)|^2\dd\xi\\
    &=\int_\R\Big(-\frac{1+\xi^2}{\sqrt{1+\xi^2}}+\frac{1+2\xi^2}{2\sqrt{1+\xi^2}}\Big)|\hat{v}(\xi)|^2\dd\xi\\
    &= -\frac{1}{2}\int_\R \frac{1}{\sqrt{1+\xi^2}}|\hat{v}(\xi)|^2\dd\xi\\
    &= -\frac{1}{2}\int_\R v\frac{1}{\sqrt{\textup{id}-\partial_x^2}}v.
\end{align*}

For the second one, an other integration by parts gives:
\begin{align*}
    \int_\R xv'(x)v(x)\dd x = \int_\R \frac{1}{2}x\partial_x(v(x)^2)\dd x = -\frac{1}{2}\int_\R v^2.
\end{align*}

Likewise, the third one becomes:
\begin{align*}
    \int_\R xv'(x)v''(x)\dd x = \frac{1}{2}\int_\R x \partial_x((\partial_xv(x))^2)\dd x= -\frac{1}{2}\int_\R (v')^2.
\end{align*}

For the fourth and last one,

\begin{align*}
    \frac{1}{2}\int_\R xv'(x)v(x)^2\dd x =\frac{1}{2}\int_\R x\frac{1}{3}\partial_x(v(x)^3)\dd x = -\frac{1}{6}\int_\R v^3.
\end{align*}

Gathering these expressions, we get:
\begin{equation}
    \frac{c}{2}\int_\R v\frac{1}{\sqrt{\textup{id}-\partial_x^2}}v - \frac{1}{2}\int_\R v^2 -\frac{1}{2}\int_\R (v')^2 -\frac{1}{6}\int_\R v^3 =0.
    \label{Poho2}
\end{equation}

To get a Pohozaev identity, it remains to make a linear combination of (\ref{Poho1}) and (\ref{Poho2}) which cancels the cubic terms. So we multiply (\ref{Poho2}) by 3 and add it to (\ref{Poho1}):
\begin{align*}
    \frac{3c}{2}\int_\R v\frac{1}{\sqrt{\textup{id}-\partial_x^2}}v -c\int_\R v\sqrt{\textup{id}-\partial_x^2}v-\frac{1}{2}\int_\R v^2-\frac{5}{2}\int_\R(v')^2=0.
\end{align*}

Therefore, $\ds c\int_\R v\Big(\frac{3}{\sqrt{\textup{id}-\partial_x^2}}v-2\sqrt{\textup{id}-\partial_x^2}v\Big)=\int_\R v^2+5\int_\R (v')^2$.
\qed
\end{dem}

\bigskip

This Pohozaev identity (\ref{Pohozaev}) allows to get a constraint on the possible speeds of solitons of equation (\ref{mon eq sans param}).

\begin{pro}
    There does not exist any soliton of speed $c\in[c_-;1]$, where 
    \begin{align*}
        c_-:=\ds-\frac{53+\sqrt{889}}{24}\sqrt{\frac{37+\sqrt{889}}{20}} \approx -6.307.
    \end{align*}
    \vspace{-0.5cm}
\end{pro}

\begin{dem}
For this, we write the Pohozaev identity (\ref{Pohozaev}) with the Fourier transform:
\begin{align*}
     c\Big(3\int_\R \frac{1}{\sqrt{1+\xi^2}}|\hat{v}(\xi)|^2\dd\xi-2\int_\R\sqrt{1+\xi^2}|\hat{v}(\xi)|^2\dd\xi\Big)=\int_\R |\hat{v}(\xi)|^2\dd\xi+5\int_\R\xi^2 |\hat{v}(\xi)|^2\dd\xi
\end{align*}
so
\begin{equation}
    \int_\R \Big(1+5\xi^2+2c\sqrt{1+\xi^2}-\frac{3c}{\sqrt{1+\xi^2}}\Big)|\hat{v}(\xi)|^2\dd\xi=0.
    \label{poho en Fourier}
\end{equation}
This prompts us to look for the $c\in\R$ such that, for any $\xi \in \R$,
\begin{align*}
    1+5\xi^2+2c\sqrt{1+\xi^2}-\frac{3c}{\sqrt{1+\xi^2}}>0.
\end{align*}
These $c$ are not possible values of speed. For this, let us solve this inequality. We begin by making the change of variable: $y:=\sqrt{1+\xi^2}\ges1$ satisfies $1+5(y^2+1)+2cy-\ds\frac{3c}{y}>0$. Hence, we are for looking for the $c\in\R$ such that, for any $y\ges1$, $5y^3-4y+c(2y^2-3)>0$.

We consider then three different cases:

\bigskip

\textbf{Case 1:} if $y=\ds\sqrt{\frac{3}{2}}$ then $2y^2-3=0$ and the inequality becomes:
\begin{align*}
    5\Bigg(\ds\sqrt{\frac{3}{2}}\Bigg)^3-4\sqrt{\frac{3}{2}}=\frac{7}{2}\sqrt{\frac{3}{2}}>0,
\end{align*}
which is true for any $c\in\R$.

\bigskip

\textbf{Case 2:} if $y<\ds\sqrt{\frac{3}{2}}$ then the inequality becomes $c<\ds\frac{5y^3-4y}{-2y^2+3}=:f(y)$.\\
Since it has to be true for any $y\in\Big[1;\sqrt{\frac{3}{2}}\Big)$, $c$ must satisfy $c\les \underset{\big[1;\sqrt{\frac{3}{2}}\big)}{\textup{inf}}f$. Let us study $f$ which is differentiable on $\Big[1;\sqrt{\frac{3}{2}}\Big)$. For any $y\in\Big[1;\sqrt{\frac{3}{2}}\Big)$,
\begin{align*}
    f'(y)&=\frac{(15y^2-4)(-2y^2+3)-(5y^3-4)(-4y)}{(-2y^2+3)^2}\\
    &=\frac{-10y^4+37y^2-12}{(-2y^2+3)^2}.
\end{align*}
To study the sign of this derivative, let us consider $g:Y\mapsto-10Y^2+37Y-12$ which has for discriminant $889>0$ so its two roots are
\begin{align*}
    Y_1=\ds\frac{-37+\sqrt{889}}{-20}\approx 0.359<1
\end{align*}
and
\begin{align*}
    Y_2=\ds\frac{-37-\sqrt{889}}{-20}\approx3.341>\ds\sqrt{\frac{3}{2}}.
\end{align*}
Therefore, $f'$ is positive on $\Big[1;\sqrt{\frac{3}{2}}\Big)$ so $f$ is increasing on $\Big[1;\sqrt{\frac{3}{2}}\Big)$ so it admits a minimum at $1$ in this interval, which is equal to $f(1)=1$. Therefore, $c$ has to satisfy $c<1$ to make the inequality true for any $x\in\Big[1;\sqrt{\frac{3}{2}}\Big)$ (the inequality is strict since the infimum is reached).

\bigskip

\textbf{Case 3:} eventually, if $y>\ds\sqrt{\frac{3}{2}}$ then the inequality becomes $c>f(y)$ so $c$ must satisfy $c\ges \underset{\big(\sqrt{\frac{3}{2}};+\infty\big)}{\textup{sup}}f$. On $\Big(\sqrt{\frac{3}{2}};+\infty\Big)$, $g$ only vanishes at $Y_2$ so $f$ admits a maximum on this interval at $y_2:=\ds\sqrt{Y_2}$. Therefore, $c$ has to satisfy
\begin{align*}
    c>f(y_2)=\ds-\frac{53+\sqrt{889}}{24}\sqrt{\frac{37+\sqrt{889}}{20}}=:c_-.
\end{align*}

\bigskip

In conclusion, if $c\in (c_-;1)$ then, for any $y\ges 1$, $1+5(y^2+1)+2cy-\ds\frac{3c}{y}>0$. As a consequence, for these values of $c$, the identity (\ref{poho en Fourier}) cannot be satisfied so there do not exist solitons of those speeds. 

Moreover, if $c=c_-$ or $c=1$ then $\ds \xi\in\R\mapsto 1+5\xi^2+2c\sqrt{1+\xi^2}-\frac{3c}{\sqrt{1+\xi^2}}$ only vanishes at isolated points so $\hat{v}$ is necessarily equal to zero almost everywhere, which is not possible for a soliton.  \qed
\end{dem}

\bigskip

This means that there could exist solitons of speed strictly less than $c_-$, or greater than 1. In the following, we will focus on the case $c>1$.

\subsection{Introduction of the minimisation problem}

\ \ \ \ \ We want to prove that equation (\ref{eq TWc}) has a solution with speed $c>1$. For this, the natural idea is to note first that equation (\ref{mon eq sans param}) is hamiltonian: it can be written $\partial_tu=J \ds\frac{\delta H}{\delta u}(u)$ where $J:=\ds\frac{\partial_x}{\sqrt{\textup{id}-\partial_x^2}}$ and the hamiltonian is $H(u):=\ds\frac{1}{2}\int_\R\big((\partial_xu)^2-u^2-\frac{1}{3}u^3\big)$. So a natural minimisation problem to consider would be to minimise $H(u)$ under the constraint $\|u\|_{H^\frac{1}{2}}=1$. However, solving this problem is hard and the concentration-compactness method from \cite{lions1984} seems to be failing since the hamiltonian is not homogeneous and does not allow to exclude dichotomy.\\

For this reason, we rather draw inspiration from \cite{chen2011} which proves the existence of solitons for a abcd-Boussinesq system with a modified hamiltonian, which is quadratic. Let $p>0$ and $\gamma>\ds\frac{1}{2}$. In our case, we define, for $v\in H^1$, $P(v):=\ds\frac{1}{6}\int_\R v^3$ and the modified hamiltonian:
\begin{align*}
    H_\gamma(v):=\ds -\frac{1}{2}\int_\R v^2+\frac{1}{2}\int_\R(\partial_xv)^2+\gamma\int_\R\big(\sqrt[4]{\textup{id}-\partial_x^2}v\big)^2.
\end{align*}
We want to minimise $H_\gamma(v)$ under the constraint $P(v)=p$, for $v\in H^1$. It turns out that we can ask furthermore for $v$ to be even (which means that it has to satisfy $v=v(-\cdot)$ up to translations), without causing any further problems. Therefore, we consider directly the minimisation problem: 
\begin{equation}
    m_p(\gamma) := \textup{inf}\left\{ H_\gamma(v) \ ; \ v\in H^1 \ ; \ v \textup{ even }; P(v)=p\right\}\!.
    \label{pb min}
\end{equation}

\bigskip

\begin{pro}
    For any $p>0$ and $\gamma>\ds\frac{1}{2}$, $m_p(\gamma)$ is well defined.
\end{pro}

\begin{dem}
For $v\in H^1$ even,
\begin{align*}
    H_\gamma(v)&:=\ds -\frac{1}{2}\int_\R v^2+\frac{1}{2}\int_\R(\partial_xv)^2+\gamma\int_\R\big(\sqrt[4]{\textup{id}-\partial_x^2}v\big)^2\\
    &=\int_\R \Big(\frac{1}{2}(\xi^2-1)+\gamma\sqrt{1+\xi^2}\Big)|\widehat{v}(\xi)|^2\dd\xi.
\end{align*}
Let $\ds a_\gamma:\xi\in\R\mapsto\frac{1}{2}(\xi^2-1)+\gamma\sqrt{1+\xi^2}$. We have $a_\gamma'(\xi)=\xi\Big(\ds1+\frac{\gamma}{\sqrt{1+\xi^2}}\Big)$ with $\gamma>\ds\frac{1}{2}$ so $a_\gamma$ is minimal at 0 and $a_\gamma(0)=\ds-\frac{1}{2}+\gamma>0$. Therefore, for any $v\in H^1, H_\gamma(v)\ges0$. Furthermore, there exists $v\in H^1$ such that $P(v)=p$ so $m_p(\gamma)$ is well defined.\qed
\end{dem}
\bigskip

More precisely, there is coercivity:

\begin{lem}
   For any $\gamma>\ds\frac{1}{2}$ and $v\in H^1$ even, $H_\gamma(v) \ges C_\gamma \|v\|_{H^1}^2$, where $C_\gamma := \ds \textup{min}\Big(\gamma-\frac{1}{2},\frac{1}{2}\Big)>0$.
   \label{coercivité}
\end{lem}

\begin{dem}
    For any $v\in H^1$,
\begin{align*}
    H_\gamma(v)&=-\frac{1}{2}\|v\|_{L^2}^2+\frac{1}{2}\|\partial_xv\|_{L^2}^2+\gamma\|v\|_{H^\frac{1}{2}}^2\\
    &\ges \big(\gamma -\frac{1}{2}\big)\|v\|_{L^2}^2+\frac{1}{2}\|\partial_xv\|_{L^2}^2 \ \ \ (\textup{since } \|v\|_{L^2}^2 \les \|v\|_{H^\frac{1}{2}}^2)\\
    &\ges \textup{min}\Big(\gamma-\frac{1}{2},\frac{1}{2}\Big)\|v\|_{H^1}^2\\
H_\gamma(v)  &\ges C_\gamma \|v\|_{H^1}^2,
\end{align*}
 where $C_\gamma := \ds \textup{min}\Big(\gamma-\frac{1}{2},\frac{1}{2}\Big)$ does not depend on $v$.
\qed
\end{dem}

\subsection{Resolution of the minimisation problem}

\begin{lem}
    For any $p>0$, $m_p(\gamma)=p^\frac{2}{3}m_1(\gamma)>0$.
    \label{homogénéité}
\end{lem}

\begin{dem}
    Indeed, for any $u \in H^1$ even such that $P(u)=1$, we have $\ds\frac{1}{6}\int_\R u^3=1$ so:\\
    $P(p^\frac{1}{3}u)=\ds\frac{1}{6}\int_\R (p^\frac{1}{3}u)^3=p$ and $H_\gamma(p^\frac{1}{3}u)=p^\frac{2}{3}H_\gamma(u)$ since there are only quadratic terms in $H_\gamma$. Therefore, 
    \begin{align*}
    \vspace{-0.5cm}
        \textup{inf}\left\{ H_\gamma(v) \ ; \ v\in H^1 \ ; \ v \textup{ even }; P(v)=1\right\}=\textup{inf}\left\{ \frac{1}{p^{2/3}}H_\gamma(v) \ ; \ v\in H^1 \ ; \ v \textup{ even }; P(v)=p\right\}
    \end{align*}
    so $m_p(\gamma)=p^\frac{2}{3}m_1(\gamma)$.\\
    Furthermore, since $H^1 \hookrightarrow L^3$, for any $u \in H^1$ even with $P(u)=1$,\\
    \begin{align*}
        H_\gamma(u)\ges C_\gamma\|u\|_{H^1}^2\ges \ds\frac{C_\gamma}{C_s^2}\|u\|_{L^3(\R)}^2=6^\frac{2}{3}\frac{C_\gamma}{C_s^2},
    \end{align*}
    which does not depend on $u$ so $m_1(\gamma)>0$.
    \qed
\end{dem}

\bigskip

Consequently, we will assume in the following that $p=1$: if $u_*$ is a minimiser for $p=1$ then $p^\frac{1}{3}u_*$ is a minimiser for $p$.

By sequential characterisation of the infimum, there exists a sequence $(u_n)_{n\in\N}\subset H^1$ of even functions such that: $\forall n\in\N, P(u_n)=1$ and $H_\gamma(u_n)\underset{n\to+\infty}{\longrightarrow}m_1(\gamma)$. \\
We have $C_\gamma\|u_n\|_{H^1}^2\les H_\gamma(u_n)\underset{n\to+\infty}{\longrightarrow}m_1(\gamma)$ so $(u_n)$ is uniformly bounded in $H^1$.% there exists $u\in H^1$ such that, up to an extraction, $u_n \underset{n\to+\infty}{\rightharpoonup}u$ in $H^1$.

\bigskip
%To prove that $(H_\gamma(u_n))$ converges to $H_\gamma(u)$, 
In the following, we prove the concentration-compactness theorem from \cite{lions1984} in our specific case, as in \cite{chen2011}. For any $n\in \N$, let $\rho_n:=u_n^2+(\partial_xu_n)^2$.\\
Since $(u_n)$ is bounded in $H^1$, $\lambda:=\ds\underset{n\to+\infty}{\textup{lim}}\int_\R \rho_n$ exists, up to an extraction.\\
For any $n\in \R$, let $M_n: r\ges 0 \mapsto \underset{y\in\R}{\textup{sup}}\ds\int_{y-r}^{y+r}\rho_n \in [0;\lambda]$.\\
Since $(M_n)$ is a sequence of functions which is uniformly bounded, it converges to a punctual limit function $M:[0;+\infty) \to [0;\lambda]$.\\
Finally, let $\lambda_0:= \underset{r\to+\infty}{\textup{lim}}M(r) \ \Big(=\underset{r\to+\infty \ }{\textup{lim}} \underset{n\to+\infty}{\textup{lim}} \underset{y\in \R}{\textup{sup}}\ds \int_{y-r}^{y+r}\rho_n\Big) \in [0;\lambda]$.\\
We are going to prove next that there is no vanishing ($\lambda_0\neq 0$) and no dichotomy $(\lambda_0 \notin (0;\lambda))$.

\begin{pro}
    Vanishing does not occur: $\lambda_0\neq 0$.
\end{pro}
\begin{dem}
    For the sake of contradiction, we assume that $\underset{n\to+\infty}{\textup{lim}} \underset{y\in \R}{\textup{sup}}\ds \int_{y-\frac{1}{2}}^{y+\frac{1}{2}}\rho_n=0$.\\
For $j\in \Z$, let $I_j:=\Big[j-\ds\frac{1}{2};j+\frac{1}{2}\Big]$. We have, for $n\in\N$:
\begin{align*}
    \left|P(u_n)\right|=\left|\frac{1}{6}\int_\R u_n^3\right|=\left|\sum_{j=-\infty}^{+\infty}\int_{I_j}u_n^3\right| \les \sum_{j=-\infty}^{+\infty}\int_{I_j}|u_n|u_n^2\les \sum_{j=-\infty}^{+\infty}\|u_n\|_{L^\infty(I_j)}\int_{I_j}u_n^2
\end{align*}
with, since $u_n\in H^1$ and by the Cauchy-Schwarz inequality, for any $(x,y)\in I_j^2$,
\begin{align*}
    |u_n(x)|\les |u_n(y)|+\left|\int_x^y|\partial_xu_n|\right| \les |u_n(y)|+\|\partial_xu_n\|_{L^2(I_j)}.
\end{align*}
Hence,
\vspace{-0.3cm}
\begin{align*}
    |u_n(x)|^2 \les |u_n(y)|^2+\|\partial_xu_n\|_{L^2(I_j)}^2 + 2|u_n(y)|\|\partial_xu_n\|_{L^2(I_j)} \les 2|u_n(y)|^2+2\|\partial_xu_n\|_{L^2(I_j)}^2
\end{align*}
and we integrate over $y\in I_j$:  $\ds|u_n(x)|^2\les 2(\|u_n\|_{L^2(I_j)}^2+\|\partial_xu_n\|_{L^2(I_j)}^2)$
to get the existence of a $C>0$ such that:
\begin{align*}
    \|u_n\|_{L^\infty(I_j)}^2:=\Big(\underset{x\in I_j}{\textup{sup}}|u_n(x)|\Big)^2&\les C\int_{I_j}(u_n^2+(\partial_xu_n)^2) \les C\underset{y\in\R}{\textup{sup}}\int_{y-\frac{1}{2}}^{y+\frac{1}{2}}\rho_n.
\end{align*}
Therefore,
\begin{align*}
    \left|P(u_n)\right|\les \sum_{j=-\infty}^{+\infty}\|u_n\|_{L^\infty(I_j)}\int_{I_j}u_n^2 &\les \sum_{j=-\infty}^{+\infty} \sqrt{C\underset{y\in\R}{\textup{sup}}\int_{y-\frac{1}{2}}^{y+\frac{1}{2}}\rho_n}\int_{I_j}u_n^2\\
    &\les \sqrt{C\underset{y\in\R}{\textup{sup}}\int_{y-\frac{1}{2}}^{y+\frac{1}{2}}\rho_n}\int_\R u_n^2
\end{align*}
As $(u_n)$ is bounded in $H^1$, it is so in $L^2$ so the assumption gives that:
\begin{align*}
    \left|P(u_n)\right|\les \sqrt{C\underset{y\in\R}{\textup{sup}}\int_{y-\frac{1}{2}}^{y+\frac{1}{2}}\rho_n}\|u_n\|_{L^2}^2 \underset{n\to+\infty}{\longrightarrow}0,
\end{align*}
which is a contradiction with the fact that $P(u_n)=1$ for any $n\in \N$.\\
Hence, since $\rho_n\ges 0 $ for any $n\in \N$, there exists $m>0$ such that $\underset{n\to+\infty}{\textup{lim}} \underset{y\in \R}{\textup{sup}}\ds \int_{y-\frac{1}{2}}^{y+\frac{1}{2}}\rho_n\ges m>0$ so $\lambda_0\ges m >0$: there is not vanishing.\qed
\end{dem} 

\bigskip

To prove that there can neither be dichotomy, we will need the following lemma:

\begin{lem}
Let us define $\varphi\in \mathcal{C}^\infty_c(\R,[0,+\infty))$ such that $\textup{Supp}(\varphi)\subset [-2;2]$ and $\varphi\big|_{[-1;1]}=1$, and $\psi \in \mathcal{C}^\infty(\R,[0,+\infty))$ such that $\varphi^2+\psi^2=1$ on $\R$. Next, for a $r>0$ and for any $n\in \N$ and $x\in\R$, let 
\begin{align*}
    v_n(x):=\varphi\Big(\ds\frac{x-y_n}{r}\Big)u_n(x)&, \ \varphi_r(x):=\varphi\Big(\ds\frac{x}{r}\Big), \\
    w_n(x):=\psi\Big(\ds\frac{x-y_n}{r}\Big)u_n(x) &\textup{ and } \psi_r(x):=\psi\Big(\ds\frac{x}{r}\Big).
\end{align*}
There exist $R>0$ and $N\in \N$ large enough such that, for any $n \in \llbracket N,+\infty \llbracket$ and $r\ges R$,
\begin{align}
    &i) \ H_\gamma(u_n)=H_\gamma(v_n)+H_\gamma(w_n)+O\Big(\frac{1}{r}\Big),\\
    &ii) \ P(u_n)=P(v_n)+P(w_n)+O\Big(\frac{1}{r}\Big).
\end{align}
\end{lem}

\begin{dem}
 Let $n\in \N$ and $r>0$. In the following, we do not write the variables: all the functions will be evaluated at the integration variable except $\varphi_r$ and $\psi_r$ which will be evaluated at $(\cdot-y_n)$ each time they appear.\\
$\indent i)$ By definition of $H_\gamma$ and since $\varphi^2+\psi^2=1$, we have:
    \begin{align*}
        H_\gamma(v_n)+H_\gamma(w_n)&=-\frac{1}{2}\int_\R u_n^2+\frac{1}{2}\int_\R (\partial_xu_n)^2+\frac{1}{2}\int_\R\big((\partial_x\varphi_r)^2+(\partial_x\psi_r)^2\big)u_n^2\\
        &+\int_\R(\partial_x\varphi_r+\partial_x\psi_r)\partial_xu_n
        +\int_\R\big(\sqrt[4]{\textup{id}-\partial_x^2}v_n\big)^2+\int_\R\big(\sqrt[4]{\textup{id}-\partial_x^2}w_n\big)^2.
    \end{align*}
Since $\partial_x\varphi_r=O\Big(\ds\frac{1}{r}\Big)$ and likewise for $\partial_x\psi_r$, with $(u_n)$ bounded in $H^1$ and independent of $r$, we have:
\begin{align*}
    H_\gamma(v_n)+H_\gamma(w_n)&=-\frac{1}{2}\int_\R u_n^2+\frac{1}{2}\int_\R (\partial_xu_n)^2+O\Big(\frac{1}{r}\Big)\\ 
    &\ \ \ +\int_\R\big(\sqrt[4]{\textup{id}-\partial_x^2}v_n\big)^2+\int_\R\big(\sqrt[4]{\textup{id}-\partial_x^2}w_n\big)^2.
\end{align*}
It remains to control the non-local terms. Let $A:=\sqrt[4]{\textup{id}-\partial_x^2}$.\\
We have $Av_n=A(\varphi_ru_n)=\varphi_rAu_n+[A,\varphi_r]u_n$ so:
\begin{align*}
    \|Av_n\|_{L^2}^2=\int_\R\varphi_r^2(Au_n)^2+2\int_\R\varphi_r(Au_n)[A,\varphi_r]u_n+\|[A,\varphi_r]u_n\|_{L^2}^2
\end{align*}
and similarly for $w_n$:
\begin{align*}
    \|Aw_n\|_{L^2}^2=\int_\R\psi_r^2(Au_n)^2+2\int_\R\psi_r(Au_n)[A,\psi_r]u_n+\|[A,\psi_r]u_n\|_{L^2}^2.
\end{align*}
Thus,
\begin{align*}
    \|Av_n\|_{L^2}^2+ \|Aw_n\|_{L^2}^2&=\int_\R(\varphi_r^2+\psi_r^2)(Au_n)^2+2\int_\R\varphi_r(Au_n)[A,\varphi_r]u_n\\
    &\ \ \ +2\int_\R\psi_r(Au_n)[A,\psi_r]u_n +\|[A,\varphi_r]u_n\|_{L^2}^2+\|[A,\psi_r]u_n\|_{L^2}^2
\end{align*}
so, by the Cauchy-Schwarz inequality,
\begin{align*}
    \|Av_n\|_{L^2}^2&+ \|Aw_n\|_{L^2}^2\les \|Au_n\|_{L^2}^2+2\|\varphi_r(Au_n)\|_{L^2}\|[A,\varphi_r]u_n\|_{L^2}\\
    &\ \ \ \ \ \ \ \ +2\|\psi_r(Au_n)\|_{L^2}\|[A,\psi_r]u_n\|_{L^2}+\|[A,\varphi_r]u_n\|_{L^2}^2+\|[A,\psi_r]u_n\|_{L^2}^2.
\end{align*}
Furthermore, $\|\varphi_r(Au_n)\|_{L^2}\les \|\varphi\|_{L^\infty}\|Au_n\|_{L^2}\les \|u_n\|_{H^1}\les C$ since $(u_n)$ is uniformly bounded in $H^1$. It remains to estimate the norm of the commutator. For this, we can for instance use \cite[proposition B.8.(1)]{lannes2013}, which gives:
%For this, we use Plancherel formula and compute beforehand its Fourier transform. Let $a:\xi\in\R\mapsto (1+\xi^2)^\frac{1}{4}$. For any $\xi\in \R$,
%\begin{align*}
%    \mathcal{F}([A,\varphi_r]u_n)(\xi)&=\mathcal{F}(A(\varphi_ru_n))(\xi)-\mathcal{F}(\varphi_rAu_n)(\xi) \\
%    &= a(\xi)(\widehat{\varphi_r}*\widehat{u_n})(\xi)-(\widehat{\varphi_r}*\widehat{Au_n})(\xi)\\
%    &=    \frac{1}{\sqrt{2\pi}}\int_\R \big(a(\xi)-a(\eta)\big)\widehat{\varphi_r}(\xi-\eta)\widehat{u_n}(\eta)\dd\eta\\
%    &= \frac{1}{\sqrt{2\pi}}\int_\R \Big(-i\frac{a(\xi)-a(\eta)}{\xi-\eta}\Big)\widehat{\varphi_r'}(\xi-\eta)\widehat{u_n}(\eta)\dd\eta
%\end{align*}
%and we use the Coifman-Meyer bilinear estimates (see theorem 1 from \cite{coifman}) with the symbol $m:(\xi,\eta)\in \R^2 \mapsto \ds-i\frac{a(\xi)-a(\eta)}{\xi-\eta}$ (which is regular out of the origin and its first partial derivatives increase their rate of decay at infinity by the order of that derivative) to get:
\begin{align*}
    \|[A,\varphi_r]u_n\|_{L^2} %= \|\mathcal{F}([A,\varphi_r]u_n)\|_{L^2} 
    \les C(\|\varphi_r'\|_{L^\infty}\|u_n\|_{L^2}+\|\varphi_r'\|_{L^2}\|u_n\|_{L^\infty})
    \les \frac{C}{r},
\end{align*}
where the constant $C>0$ is independent of $n$ and $r$ (since $(u_n)$ is bounded in $H^1$).\\
We have similar estimates with $\psi_r$ so we get, for $r$ large enough:
\begin{align*}
    \|Av_n\|_{L^2}^2+ \|Aw_n\|_{L^2}^2&\les\|Au_n\|_{L^2}^2+\frac{C}{r}+\frac{C}{r}+\frac{C}{r^2}+\frac{C}{r^2}\\
    &= \|Au_n\|_{L^2}^2+O\Big(\frac{1}{r}\Big).
\end{align*}
Eventually, we get:
\begin{align*}
    H_\gamma(v_n)+H_\gamma(w_n)=-\frac{1}{2}\int_\R u_n^2+\frac{1}{2}\int_\R (\partial_xu_n)^2+\int_\R\big(\sqrt[4]{\textup{id}-\partial_x^2}u_n\big)^2+O\Big(\ds\frac{1}{r}\Big)
\end{align*}
so we have well: $H_\gamma(u_n)=H_\gamma(v_n)+H_\gamma(w_n)+O\Big(\ds\frac{1}{r}\Big)$.

\bigskip

$\indent ii)$ For $P$, we have:
\begin{align*}
    P(v_n)+P(w_n)=\frac{1}{6}\int_\R \varphi_r^3u_n^3+\frac{1}{6}\int_\R \psi_r^3u_n^3 = P(u_n)+\frac{1}{6}\int_\R (1-\varphi^3-\psi^3)u_n^3,
\end{align*}
with
\begin{align*}
    \left|\int_\R (1-\varphi^3-\psi^3)u_n^3\right|\les \|u_n\|_{L^\infty}\int_\R |1-\varphi_r^3-\psi_r^3|u_n^2 \les   \|u_n\|_{L^\infty}\int_{r\les|x-y_n|\les2r} \rho_n(x)\dd x
\end{align*}
because $\varphi$ and $\psi$ have values in $[0;1]$ and specific supports. Furthermore,
\begin{align*}
    \int_{r\les|x-y_n|\les2r} \rho_n(x)\dd x = \int_{y_n-2r}^{y_n+2r}\rho_n-\int_{y_n-r}^{y_n+r}\rho_n \les \lambda_0+ \frac{C}{r}-\lambda_0+\frac{C}{r}
    \end{align*}
as seen before, so we can conclude: $P(u_n)=P(v_n)+P(w_n)+O\Big(\ds\frac{1}{r}\Big)$. \qed    
\end{dem}

\begin{pro}
    Dichotomy does not occur: $\lambda_0\notin (0;\lambda)$.
\end{pro} 
\begin{dem}
By contradiction, we assume that $\lambda_0 \in (0;\lambda)$. By definition of $\lambda_0$, for $\varepsilon>0$, there exists $r>0$ such that $\ds\lambda_0-\frac{\varepsilon}{2}<M(r)\les M(2r)\les \lambda_0$ and there exists $N\in \N$ such that, for any $n \in \llbracket N,+\infty \llbracket$, $\ds\lambda_0-\frac{2\varepsilon}{3}\les M_n(r)\les M_n(2r)\les \lambda_0+\frac{2\varepsilon}{3}$. Therefore, by definition of $M_\cdot$, for any $n \in \llbracket N,+\infty \llbracket$, there exists $y_n \in \R$ such that $\lambda_0-\varepsilon <\ds\int_{y_n-r}^{y_n+r}\rho_n$ and $\ds\int_{y_n-2r}^{y_n+2r}\rho_n < \lambda_0+\varepsilon$.\\

\bigskip

Now, let $(v_n)$ and $(w_n)$ be defined as in the previous lemma. Since $(u_n)$ is bounded in $H^1$, so are $(v_n)$ and $(w_n)$. Hence, $(P(v_n))$ and $(P(w_n))$ are bounded (in $\R$) so there exist (up to extractions) $\sigma:=\underset{n\to+\infty}{\textup{lim}}P(v_n)$ and $\tilde{\sigma}:=\underset{n\to+\infty}{\textup{lim}}P(w_n)$.\\
By the previous lemma and since $\underset{n\to+\infty}{\textup{lim}}P(u_n)=1$, we have $\sigma+\tilde{\sigma}=1$.

In the following, we consider the three different possible cases.\\

\textbf{Case 1:} we assume that $\sigma \in (0;1)$. We have, with the previous notations:
\begin{align*}
    H_\gamma(u_n)&=H_\gamma(v_n)+H_\gamma(w_n)+O(\varepsilon)\\
    &\ges m_{P(v_n)}(\gamma)+m_{P(w_n)}(\gamma)+O(\varepsilon) \ \ \ (\textup{by definition of } m_\cdot (\gamma))\\
    &= P(v_n)^\frac{2}{3}m_1(\gamma)+P(w_n)^\frac{2}{3}m_1(\gamma)+O(\varepsilon) \ \ \ (\textup{by lemma \ref{homogénéité}})
\end{align*}
so, by making $n$ tend to $+\infty$, we get: $m_1(\gamma)\ges (\sigma^\frac{2}{3}+\tilde{\sigma}^\frac{2}{3})m_1(\gamma)+O(\varepsilon)$.\\
Therefore, $\varepsilon \to 0$ gives: $m_1(\gamma)\ges(\sigma^\frac{2}{3}+\tilde{\sigma}^\frac{2}{3})m_1(\gamma)=F(\sigma)m_1(\gamma)$ where $F:\sigma\mapsto\sigma^\frac{2}{3}+(1-\sigma)^\frac{2}{3}$ is increasing on $\big[0;\frac{1}{2}\big]$ and decreasing on $\big[\frac{1}{2};1\big]$ with $F(0)=F(1)=1$ so $F(\sigma)>1$ for any $\sigma\in (0;\!1)$. Hence, $m_1(\gamma)\ges F(\sigma)m_1(\gamma)>m_1(\gamma)$, which is a contradiction.\\

\textbf{Case 2:} we assume now that $\sigma=0$ (or $\sigma=1$ likewise). We have:
\begin{align*}
    H_\gamma(v_n)&\ges C_\gamma \|v_n\|_{H^1}^2 \ \ \ (\textup{by lemma \ref{coercivité}})\\
    &=C_\gamma \int_\R \big(v_n^2+(\partial_xv_n)^2\big)\\
    &=C_\gamma \int_{|x-y_n|\les 2r}\big(v_n^2+(\partial_xv_n)^2\big) + O(\varepsilon)\\
    &\ges C\lambda_0 + O(\varepsilon), \ \textup{for a }C>0. 
\end{align*}
\vspace{-0.3cm}
Hence,
\begin{align*}
    H_\gamma(u_n)=H_\gamma(v_n)+H_\gamma(w_n)+O(\varepsilon)
    &\ges C\lambda_0+m_{P(w_n)}(\gamma)+O(\varepsilon)\\
    &= C\lambda_0+P(w_n)^\frac{2}{3}m_1(\gamma)+O(\varepsilon)\\
    &\underset{n\to+\infty}{\longrightarrow} C\lambda_0+m_1(\gamma)+O(\varepsilon) \ \ \ (\textup{because }\tilde{\sigma}=1).
\end{align*}
By proceeding as before, we get: $m_1(\gamma)\ges C\lambda_0+m_1(\gamma)>m_1(\gamma)$ because $\lambda_0>0$, which is also a contradiction.\\

\textbf{Case 3:} we assume eventually that $\sigma>1$ (or $\sigma<0$ likewise). We have:
\begin{align*}
    H_\gamma(u_n)&=H_\gamma(v_n)+H_\gamma(w_n)+O(\varepsilon) \ges P(v_n)^\frac{2}{3}m_1(\gamma)+O(\varepsilon) \ \ \ (\textup{since }H_\gamma(w_n)\ges0).
\end{align*}
Always by the same way, we get: $m_1(\gamma)\ges \sigma^\frac{2}{3}m_1(\gamma)>m_1(\gamma)$ because $\sigma>1$, which is a contradiction.\\
Therefore, none of these three cases is possible so $\lambda_0\notin (0;\!\lambda)$: there is no dichotomy.\qed
\end{dem}

\bigskip

We deduce that $\lambda_0=\lambda$, there is concentration and the sequence $(\rho_n)$ is tight: there exists a sequence of real numbers $(y_n)$ such that, for any $\varepsilon>0$, there exists $r>0$ such that $\ds\int_{y_n-r}^{y_n+r}\rho_n > \lambda-\varepsilon$. It is crucial to prove the main result:

\begin{theo}
    The problem $m_1(\gamma) := \textup{inf}\left\{ H_\gamma(v) \ ; \ v\in H^1 \ ; \ v \textup{ even } ; \ P(v)=1\right\}$ admits a minimiser $u$.
\end{theo}

\begin{dem}
    We also draw inspiration from \cite{chen2011} for this proof. As seen before, 
    the minimizing sequence $(u_n)$ is uniformly bounded in $H^1$. Thus, up to a subsequence, $u_n \underset{n\to+\infty}{\rightharpoonup} u$ in $H^1$. By local compact embedding, up to another subsequence, $(u_n)$ converges strongly to $u$ in $L^2_\textup{loc}$. Since the functions $u_n$ are even, their limit $u$ is also even.
    
    Let us prove that the convergence is strong in $L^2$. Let $\varepsilon>0$. There exists $r_0>0$ such that $\ds\int_{|x|>r_0}u^2 <\varepsilon$. Moreover, since the minimising sequence $(u_n)$ is tight, there exists $N\in \N$ and $r>r_0$ such that for any $n \in \llbracket N,+\infty\llbracket$, 
    \begin{align*}
        \int_{|x|>r} u_n^2 < \varepsilon.
    \end{align*}
    Furthermore, by the local strong convergence in $L^2$, there exists $\tilde{N}\in\llbracket N,+\infty\llbracket$ such that:
    \begin{align*}
        \ds \int_{|x|\les r}(u_n-u)^2<\varepsilon.
    \end{align*}
    Hence, for any $n \in \llbracket \tilde{N},+\infty\llbracket$, 
    \begin{align*}
        \int_\R (u_n-u)^2 &\les \int_{|x|\les r}(u_n-u)^2+\int_{|x|>r}(u_n-u)^2\\
        &\les \varepsilon + 2\int_{|x|>r}u_n^2+2\int_{|x|>r}u^2\\
        &\les \varepsilon +2\varepsilon+2\varepsilon=5\varepsilon,
    \end{align*}
    which means well that $(u_n)$ converges strongly to $u$ in $L^2$.\\
    
    Next, for any $n \in \N$, we have:
    \begin{align*}
        \int_\R |u_n^3-u^3| &\les \int_\R |u_n^3-uu_n^2|+\int_\R |uu_n^2-u^3|\\
        &\les \|u_n\|_{L^\infty} \int_\R |u_n||u_n-u|+\|u\|_{L^\infty}\int_\R |u_n-u||u_n+u|\\
        &\les \|u_n\|_{L^\infty}\|u_n\|_{L^2}\|u_n-u\|_{L^2}+\|u\|_{L^\infty}\|u_n-u\|_{L^2}\|u_n+u\|_{L^2}\\
        &\les C\|u_n-u\|_{L^2},
    \end{align*}
    where the constant $C$ does not depend on $n$ because $(u_n)$ is uniformly bounded in $H^1$ and there is a Sobolev embedding between $H^1$ and $L^\infty$.\\
    Therefore, $1=P(u_n) \underset{n\to+\infty}{\longrightarrow}P(u)$ so $P(u)=1$.\\

    Finally, lemma \ref{coercivité} gives, for any $n\in\N$:
    \begin{align*}
        0\les C_\gamma\|u_n-u\|_{H^1}^2&\les H_\gamma(u_n-u)\\
        &= H_\gamma(u_n)+H_\gamma(u)+\int_\R u_nu-\int_\R \partial_xu_n\partial_xu-2\gamma\int_\R \big(\sqrt{\textup{id}-\partial_x^2}u_n\big)u
    \end{align*}
    so, since $u_n \underset{n\to+\infty}{\rightharpoonup}u$ in $H^1$ and $P(u)=1$, $n\to+\infty$ gives:
    \begin{align*}
        0\les m_1(\gamma)+H_\gamma(u)-2H_\gamma(u)=m_1(\gamma)-H_\gamma(u)\les 0.
    \end{align*}
    Thus, $H_\gamma(u)=m_1(\gamma)=\underset{n\to+\infty}{\textup{lim}}H_\gamma(u_n)$ with $P(u)=1$ and $(u_n)$ converges strongly to $u$ in $H^1$ so $u$ is a minimiser of the problem considered. \qed
\end{dem}

\bigskip

As a consequence of lemma \ref{homogénéité}, problem (\ref{pb min}) admits a minimiser for any $p>0$.

\subsection{Euler-Lagrange equation}

\ \ \ \ By writing the Euler-Lagrange equation associated with problem (\ref{pb min}) and choosing good values of $\gamma$ and $p$, we get the existence result:

\begin{theo}
    There exists a solution of \textup{(\ref{eq TWc})} for each $c>1$; consequently \textup{(\ref{mon eq sans param})} admits an even soliton of speed $c>1$.
\end{theo}

\begin{dem}
Let $c>1$. The Lagrangian of problem (\ref{pb min}) is $\mathcal{L}_\gamma(u):=H_\gamma(u)-\lambda(P(u)-p)$ where $\lambda \in \R$ is the Lagrange multiplier. The minimiser $u$ of this problem is even and solves $\ds\frac{\delta\mathcal{L}_\gamma}{\delta u}(u)=0$ (see the notations in the introduction). %Let us compute the variational derivatives appearing in $\mathcal{L}_\gamma$: for any $u$ and $v$ in $H^1$,
%\begin{align*}
%    \frac{\dd}{\dd\varepsilon}\int_\R (u+\varepsilon v)^3\Big|_{\varepsilon=0} = \frac{\dd}{\dd\varepsilon}\int_\R (u^3+3\varepsilon u^2v+3\varepsilon^2uv^2+\varepsilon^3v^3)\Big|_{\varepsilon=0}=3\int_\R u^2v,
%\end{align*}
%\begin{align*}
%    \frac{\dd}{\dd\varepsilon}\int_\R (u+\varepsilon v)^2\Big|_{\varepsilon=0} = \frac{\dd}{\dd\varepsilon}\int_\R (u^2+2\varepsilon uv+\varepsilon^2v^2)\Big|_{\varepsilon=0}=2\int_\R uv,
%\end{align*}
%\begin{align*}
%    \frac{\dd}{\dd\varepsilon}\int_\R (\partial_x(u+\varepsilon v))^2\Big|_{\varepsilon=0} = \frac{\dd}{\dd\varepsilon}\int_\R \big((\partial_xu)^2+2\varepsilon \partial_xu\partial_xv+\varepsilon^2(\partial_xv)^2\big)\Big|_{\varepsilon=0}&=2\int_\R \partial_xu\partial_xv\\
%    &=-2\int_\R \partial_x^2uv
%\end{align*}
%and, likewise,
%\begin{align*}
%    \frac{\dd}{\dd\varepsilon}\Big(\int_\R \big(\sqrt[4]{\textup{id}-\partial_x^2}(u+\varepsilon v)\big)^2\Big)\Big|_{\varepsilon=0}
%    &=2\int_\R \sqrt{\textup{id}-\partial_x^2}uv.
%\end{align*}
%Therefore,  
We have:
\begin{align*}
    \frac{\delta\mathcal{L}_\gamma}{\delta u}(u) = -u-\partial_x^2u +2\gamma\sqrt{\textup{id}-\partial_x^2}u-\frac{\lambda}{2}u^2,
\end{align*}
so $u$ is solution of:
\begin{align*}
    u+\partial_x^2u +\frac{\lambda}{2}u^2-2\gamma\sqrt{\textup{id}-\partial_x^2}u=0.
\end{align*}
To get (\ref{eq TWc}), we first choose $\gamma:=\ds\frac{c}{2}>\frac{1}{2}$, so that:
\begin{align*}
    u+\partial_x^2u +\frac{\lambda}{2}u^2-c\sqrt{\textup{id}-\partial_x^2}u=0.
\end{align*}
Next, we would like to have $\lambda=1$. Let us multiply the previous equation by $u$ and integrate over $\R$:
\begin{align*}
    \int_\R u^2-\int_\R(\partial_xu)^2+\frac{\lambda}{2}\int_\R u^3-2\int_\R\big(\sqrt[4]{\textup{id}-\partial_x^2}u\big)^2=0,
\end{align*}
so $\ds\frac{\lambda}{2}\int_\R u^3=2H_\gamma(u)=2m_p(\gamma)$ because $u$ is a minimiser, with $\ds\frac{1}{6}\int_\R u^3=p$ so it becomes $\lambda=\ds\frac{2m_p(\gamma)}{3p}=\frac{2p^\frac{2}{3}m_1(\gamma)}{3p}=\frac{2}{3}p^\frac{-1}{3}m_1(\gamma)$ with $m_1(\gamma)>0$. To make $\lambda$ equal to 1, we can simply choose $p=\ds\Big(\frac{2m_1(\gamma)}{3}\Big)^3>0$.\\

Finally, for these choices of $p$ and $\gamma$, the problem (\ref{pb min}) admits a solution $u$ which is solution of (\ref{eq TWc}) so (\ref{mon eq sans param}) admits an even soliton with speed $c>1$.\qed
\end{dem}
\bigskip

We note that this soliton is in $H^1$ since it minimises (\ref{pb min}).

\subsection{Properties of the solitons}
\ \ \ \ \ We conclude this paper by proving that these solitons are positive and studying their regularity and their exponential decay. 

\begin{theo}
    If $v \in H^1$ is a non-zero solution of \textup{(\ref{eq TWc})} for a $c>1$ then $v$ is positive on $\R$.
    \label{positivité}
\end{theo}

\begin{dem}
Let $v$ be a non-zero solution of (\ref{eq TWc}) for a $c>1$. Computing the Fourier transform of this equation, we get, for any $\xi\in\R$:
\begin{align*}
    \big(c\sqrt{1+\xi^2}+\xi^2-1\big)\widehat{v}(\xi)=\frac{1}{2}\widehat{v^2}(\xi)
\end{align*}
so, since $c>1$, $c\sqrt{1+\xi^2}+\xi^2-1\neq 0$ for any $\xi\in \R$ and $v$ is non-zero solution of
\begin{align*}
    \widehat{v}(\xi)=\frac{1}{2(c\sqrt{1+\xi^2}-1+\xi^2)}\widehat{v^2}(\xi)=\frac{1}{2}\widehat{G_c}(\xi)\widehat{v^2}(\xi)=\frac{1}{2}\widehat{G_c*v^2}(\xi),
\end{align*}
where $\widehat{G_c}(\xi):=\ds\frac{1}{c\sqrt{1+\xi^2}-1+\xi^2}$. Therefore, $v$ is solution of $v=\ds\frac{1}{2}G_c*v^2$ so, for any $x\in\R$, $v(x)=\ds\frac{1}{2\sqrt{2\pi}}\int_\R G_c(x-y)v(y)^2\dd y$. Since $v$ is non-zero, it is enough to prove that $G_c$ is positive on $\R$. For this, we begin by writing the inverse Fourier transform and using the parity of the integrand: for any $x\in\R$,
\begin{align*}
    G_c(x)=\frac{1}{\sqrt{2\pi}}\int_\R \frac{e^{i\xi x}}{c\sqrt{1+\xi^2}-1+\xi^2}\dd\xi = \frac{2}{\sqrt{2\pi}}\int_0^{+\infty}\frac{\textup{cos}(\xi x)}{1\sqrt{1+\xi^2}-1+\xi^2}\dd\xi.
\end{align*}
To make a second degree polynomial appear, we make the change of variable $\xi=\textup{sinh}(u)$, such that: $G_c(x)=\ds\frac{2}{\sqrt{2\pi}}\int_0^{+\infty}\frac{\textup{cos}(\textup{sinh}(u))}{c(\textup{cosh}(u))-2+\textup{cosh}(u)^2}\textup{cosh}(u)\dd u$.\\
Let $P(X):=X^2+cX-2$ which has a discriminant equal to $c^2+8$ and roots $\alpha:=\ds\frac{-c+\sqrt{c^2+8}}{2}$ and $-\beta:=-\ds\frac{c+\sqrt{c^2+8}}{2}$%, such that $P(X)=(X-\alpha)(X+\beta)$
 with $\alpha>0$ and $\beta>0$. 
 %It allows to write the partial fraction decomposition: for any $u \in [0,+\infty)$,
%\begin{align*}
%    \frac{\textup{cosh}(u)}{P(u)}=\frac{1}{\alpha+\beta}\Big(\frac{\alpha}{\textup{cosh}(u)-\alpha}+\frac{\beta}{\textup{cosh}(u)+\beta}\Big)
%\end{align*}
Then, for any $x\in\R$,
\begin{align*}
    G_c(x)=\frac{2}{\sqrt{2\pi}(\alpha+\beta)}\Bigg(&\alpha\int_0^{+\infty}\frac{\textup{cosh}(u)}{\textup{cosh}(u)-\alpha}\textup{cos}(x\textup{sinh}(u))\dd u\\
    &+\beta \int_0^{+\infty}\frac{1}{\textup{cosh}(u)+\beta}\textup{cos}(x\textup{sinh}(u))\dd u\Bigg).
\end{align*}
We recognize a Laplace transform: $\ds\frac{1}{\textup{cosh}(u)-\alpha}=\int_0^{+\infty}e^{-t(\textup{cosh}(u)-\alpha)}\dd t$ for any $u\ges 0$ so, still for any $x\in \R$,
\begin{align*}
    G_c(x)=\frac{2}{\sqrt{2\pi}(\alpha+\beta)}\Bigg(&\alpha\int_0^{+\infty}e^{\alpha t}\int_0^{+\infty}e^{-t\textup{cosh}(u)}\textup{cos}(x\textup{sinh}(u))\dd u \dd t \\
    &+\beta \int_0^{+\infty}e^{-\beta t}\int_0^{+\infty}e^{-t\textup{cosh}(u)}\textup{cos}(x\textup{sinh}(u))\dd u \dd t \Bigg).
\end{align*}
Therefore, we are led to prove that: $\ds \int_0^{+\infty}e^{-t\textup{cosh}(u)}\textup{cos}(x\textup{sinh}(u))\dd u>0$ for any $t>0$ and $x\in \R$. For this, the idea is to recognize this integral as a modified Bessel function: for any $t>0$ and $x\in \R$,
\begin{equation*}
    \int_0^{+\infty}e^{-t\textup{cosh}(u)}\textup{cos}(x\textup{sinh}(u))\dd u = \int_0^{+\infty}e^{-\sqrt{x^2+t^2}\textup{cosh}(u)}\dd u.
    \label{bessel}
\end{equation*}
This identity is for instance introduced in \cite[section 3.914.4.]{gradshteyn2015} (after the change of variable $v=\textup{sinh}(u)$, take $\beta = 1$, $\gamma = 1$ and $b=x$). 
It allows to conclude: for any $x\in \R$, $G_c(x)>0$ by sum so $v(x)>0$. %This is why the solitons of (\ref{mon eq sans param}) are positive.
\qed
\end{dem}
\bigskip

\begin{pro}
    If $v\in H^1$ is a solution of \textup{(\ref{eq TWc})} then $v\in \mathcal{C}^\infty$.
\end{pro}

\begin{dem}
    Let $v \in H^1$ be a solution of $\ds v''=c\sqrt{\textup{id}-\partial_x^2}v-v-\ds\frac{1}{2}v^2$.\\
    Since $\ds \left\|\sqrt{\textup{id}-\partial_x^2}v\right\|_{L^2}=\int_\R (1+\xi^2)|\hat{v}(\xi)|^2\dd\xi=\|v\|_{H^1}$ which is finite, one has $\ds\sqrt{\textup{id}-\partial_x^2}v \in L^2$. Then, $H^1$ is an algebra so $v^2\in H^1$ and $v^2 \in L^2$ in particular. Therefore, by the previous expression, $v'' \in L^2$ if $v\in H^2$.

    Next, we can iterate by the same way: for any $m\in \N^*$, if $v\in H^m$ then $v\in H^{m+1}$. Indeed, for $v\in H^m$, one has $\ds\left\|\sqrt{\textup{id}-\partial_x^2}v\right\|_{H^{m-1}}=\ds\int_\R (1+\xi^2)^{m-1}(1+\xi^2)|\hat{v}(\xi)|^2\dd\xi = \|v\|_{H^m}<+\infty$, and $\|v^2\|_{H^m}\les C\|v\|_{H^m}^2<+\infty$ so $\ds\sqrt{\textup{id}-\partial_x^2}v\in H^{m-1}$ and $v^2\in H^m \subset H^{m-1}$. Therefore, $v''\in H^{m-1}$ and $v\in H^{m+1}$.

    Thus, by induction, $v\in H^\infty$ so $v\in \mathcal{C}^\infty$.\qed
\end{dem}
\bigskip
We can note that this proof does not require the assumption $c>1$, contrary to the next one.
\bigskip

\begin{pro}
    If $v\in H^1$ is a solution of \textup{(\ref{eq TWc})} with $c>1$ then $v\in L^1$.
\end{pro}

\begin{dem}
    We use the same notations as in the proof of proposition \ref{positivité}: a solution $v$ of (\ref{eq TWc}) solves $\ds v=\frac{1}{2}G_c*v^2$.

    Let us first prove that $G_c\in L^1$. For this, the Cauchy-Schwarz inequality gives:
    \begin{align*}
        \int_\R |G_c(x)|\dd x = \int_\R |G_c(x)|\sqrt{1+x^2}\frac{1}{\sqrt{1+x^2}}\dd x&\les \sqrt{\int_\R (1+x^2)G_c(x)^2\dd x}\sqrt{\int_\R\frac{1}{1+x^2}\dd x} \\
        &= \sqrt{\pi}\sqrt{\|G_c\|_{L^2}^2+\|xG_c(x)\|_{L^2_x}^2}.
    \end{align*}
    By the Plancherel formula,
    \begin{align*}
        \|G_c\|_{L^2}^2 =\int_\R |\widehat{G_c}(\xi)|^2\dd\xi = \int_{|\xi|\les 1}|\widehat{G_c}(\xi)|^2\dd\xi+\int_{|\xi|>1}\frac{1}{(c\sqrt{1+\xi^2}-1+\xi^2)^2}\dd\xi.
    \end{align*}
    The first term is finite since $\widehat{G_c}$ is continuous on $[-1;1]$. For the second one, for any $|\xi|>1$, one has $\sqrt{1+\xi^2}\ges |\xi|$ so $c\sqrt{1+\xi^2}-1+\xi^2\ges c|\xi|-1+\xi^2>\xi^2$ since $c>1$. Hence,
    \begin{align*}
        \int_{|\xi|>1}\frac{1}{(c\sqrt{1+\xi^2}-1+\xi^2)^2}\dd\xi \les \int_{|\xi|>1}\frac{1}{\xi^4}\dd\xi = \frac{2}{3}.
    \end{align*}
    Therefore, $\|G_c\|_{L^2}$ is finite so $G_c\in L^2$.

    Next,
    \begin{align*}
        \|xG_c(x)\|_{L^2_x}^2 = \int_\R |\widehat{xG_c}(\xi)|^2\dd\xi=\int_\R |i\partial_\xi\widehat{G_c}(\xi)|^2\dd\xi
    \end{align*}
    with, for any $\xi \in \R$, $\ds \partial_\xi\widehat{G_c}(\xi)=\frac{-\big(\frac{c\xi}{\sqrt{1+\xi^2}}+2\xi\big)}{(c\sqrt{1+\xi^2}-1+\xi^2)^2}$. In particular, $\ds \partial_\xi\widehat{G_c}$ is continuous on $\R$. For any $|\xi|>1$, one has $\ds\left|\frac{c\xi}{\sqrt{1+\xi^2}}+2\xi\right|\les (c+2)|\xi|$ and $|(c\sqrt{1+\xi^2}-1+\xi^2)^2|\ges |\xi|^4$ so:
    \begin{align*}
        \int_\R |i\partial_\xi\widehat{G_c}(\xi)|^2\dd\xi &= \int_{|\xi|\les 1}|\partial_\xi\widehat{G_c}(\xi)|^2\dd\xi+\int_{|\xi|>1}|\partial_\xi\widehat{G_c}(\xi)|^2\dd\xi \\
        &\les \int_{|\xi|\les 1}|\partial_\xi\widehat{G_c}(\xi)|^2\dd\xi+\int_{|\xi|>1}\Big(\frac{c+2}{|\xi|^3}\Big)\dd\xi,
    \end{align*}
    where these two terms are finite so $\|xG_c(x)\|_{L^2}$ is finite too.

    Consequently, using the first inequality of this proof, we get that $G_c \in L^1$.

    To conclude, we use the Young inequality for convolution. Since $v=\ds\frac{1}{2}G_c*v^2$, it gives:
    $\|v\|_{L^1} \les \ds\frac{1}{2}\|G_c\|_{L^1}\|v^2\|_{L^1}=\frac{1}{2}\|G_c\|_{L^1}\|v\|_{L^2}$, which is finite (since $G_c\in L^1$ and $v\in H^1$) so $v\in L^1$. \qed
\end{dem}
\bigskip

Finally, we prove that the solitons of (\ref{mon eq sans param}) have an exponential decay. In the following, we write $\sigma_0 := \ds\sqrt{\frac{c\sqrt{c^2+8}-2-c^2}{2}}$.
\bigskip
\begin{pro}
    For any $\sigma \in [0;\sigma_0)$, if $v\in H^1$ is a solution of \textup{(\ref{eq TWc})} with $c>1$ then $x\mapsto e^{\sigma|x|}v(x) \in L^\infty(\R)$.
\end{pro}

\begin{dem}
    To prove it, we use \cite[corollary 3.1.4]{bona1997} with here $k:=G_c$ and $G:u\mapsto u^2$. Since $v\in H^1$, it satisfies $v\underset{\pm\infty}{\rightarrow}0$. The assumption $G(u) \les |u|^r$ for any $u\in \R$ is clearly satisfied here with $r=2$. It remains to check that $\widehat{G_c} \in H^s$ for a $s>\ds\frac{1}{2}$ and that, for any $\sigma\in [0;\sigma_0)$, $\ds \int_\R e^{2\sigma|x|}|G_c(x)|^2\dd x$ is finite, to be able to use this corollary.

    Let us first prove that $\widehat{G_c} \in H^s$ for a $s>\ds\frac{1}{2}$.\\
    Let $s\in \R$. The function $\xi\in \R \mapsto (1+\xi^2)^s\ds\Bigg|\frac{1}{c\sqrt{1+\xi^2}-1+\xi^2}\Bigg|^2$ is continuous and satisfies:\\
    $(1+\xi^2)^s\ds\Bigg|\frac{1}{c\sqrt{1+\xi^2}-1+\xi^2}\Bigg|^2\underset{\xi\to\pm\infty}{\sim}\frac{1}{\xi^{4-2s}}$, so it is integrable for $s$ such that $4-2s>1$, so for $s<\ds\frac{3}{2}$. Therefore, $\widehat{G_c} \in H^s$ for any $s<\ds\frac{3}{2}$, so in particular for $s=1>\ds\frac{1}{2}$ for instance.

    Then, let us prove that, for any $\sigma\in [0;\sigma_0)$, $\ds \int_\R e^{2\sigma|x|}|G_c(x)|^2\dd x$ is finite. For this, we will use the Paley-Wiener theorem. First, $\widehat{G_c} \in L^2$ so $G_c \in L^2$ by the Plancherel formula. Second, we want to extend $\widehat{G_c}$ as a holomorphic function in a neighbourhood of the real axis. We are led to study the zeros of $D: z\in \C \mapsto c\sqrt{1+z^2}-1+z^2$. If $D(z)=0$ then $c^2(1+z^2)=(1-z^2)^2$ so $Z:=z^2$ solves $Z^2-(2+c^2)Z-c^2+1=0$. This second-degree polynomial has for discriminant $c^2(c^2+8)>0$ so its roots are $Z_\pm:= \ds\frac{2+c^2\pm c\sqrt{c^2+8}}{2}$. 

    We have $Z_+>1$ so the corresponding $z$ are real but we know that $D$ has no real zero for $c>1$.

    However, $Z_-<0$ since $c>1$ so the corresponding zeros of $D$ are $z_\pm := \pm i \sigma_0$, where $\sigma_0 := \ds\sqrt{\frac{c\sqrt{c^2+8}-2-c^2}{2}}$. We note also that $Z_->-1$ so $\sigma_0<1$.

    Therefore, the only zeros of $D$ are $z_\pm$ so we can extend $\widehat{G_c}$ as a holomorphic function on $\{z\in\C, \ |\textup{Im}(z)|<\sigma_0\}$. We still denote by $\widehat{G_c}$ this extension.

    It remains to prove that for any $y \in \R$ with $|y|<\sigma_0$, $\widehat{G_c}(\cdot+iy)\in L^2$. For any $z\in \C$, $|D(z)|\ges |z|^2-1-c\sqrt{1+|z|^2}$ % \underset{z\to+\infty}{\longrightarrow}+\infty$ 
    so there exists $A>0$ such that, for any $|z|\ges A$, $|D(z)| \ges\ds\frac{1}{2}|z|^2$. Hence, for $z= x+iy$ with $|y|\les \sigma_0$ and $|x|\ges A$, one has $|z|^2\ges x^2$ and $|\widehat{G_c}(z)| \ges \ds\frac{1}{2}|z|^2$, so that, still for $|y|\les \sigma_0$,
    \begin{align*}
        \int_\R |\widehat{G_c}(x+iy)|^2\dd x\les \int_{|x|\les A} \underset{|y|\les\sigma_0}{\textup{sup}}|\widehat{G_c}(x+iy)|^2\dd x+\int_{|x|>A}\Big(\frac{2}{x^2}\Big)^2\dd x
    \end{align*}
    Both of these terms are finite so we can conclude and use the Paley-Wiener theorem (see for instance \cite[theorem 6.8.1]{boas1954}) which gives that, for any $\sigma \in [0;\sigma_0)$, $\ds \int_\R e^{2\sigma|x|}|G_c(x)|^2\dd x$ is finite.

    Hence, by \cite[corollary 3.1.4]{bona1997}, it follows that %there is an exponential decay of the soliton $v$ (
    $x\mapsto e^{\sigma|x|}v(x) \in L^\infty(\R)$.\qed
    
\end{dem}

\bigskip
\bigskip

\appendix

\section{Appendix}

Here are commutator estimates coming from \cite{lannes2013} and used in this paper.

\begin{lem}\label{estim comm1}
    For any $s\ges 0$, there exists $C>0$ such that for any $\mu>0$, $u\in H^{s+1}$ and $v\in H^s$,
    \begin{align*}
        \left\|\Bigg[\langle D\rangle^s\frac{\partial_x}{\sqrt{\textup{id}-\mu a\partial_x^2}},u\Bigg]v\right\|_{L^2}\les C\|u\|_{H^{s+1}}\|v\|_{H^s}.
    \end{align*}
\end{lem}

\begin{dem}
    To prove it, we use \cite[proposition B.8.2]{lannes2013} with here $\sigma(D):=\langle D\rangle^s\ds\frac{\partial_x}{\sqrt{\textup{id}-\mu a \partial_x^2}}$, $t_0=s$ and the $s$ from the proposition is equal to our $s-1$. 
    %Here, $\sigma(D)$ is a Fourier multiplier of order $s+1$ uniformly with $\mu$. This gives :
    %\begin{align*}
    %    \left\|[\sigma(D),u]v\right\|_{L^2}&\les C\|\partial_xu\|_{H^s}\|v\|_{H^s}
    %\end{align*}
    %so we can conclude: $\left\|[\sigma(D),u]v\right\|_{L^2} \les C\|u\|_{H^{s+1}}\|v\|_{H^s}$.
\qed
\end{dem}
\bigskip

\begin{lem}\label{estim comm2}
    For any $s\ges 1$, there exists $C>0$ such that for any $\mu>0$, $u\in H^s$ and $v\in H^s$,
    \begin{align*}
        \left\|\Bigg[\frac{\textup{id}}{\sqrt{\textup{id}-\mu a\partial_x^2}},u]v\right\|_{L^2}\les C\big(\|\partial_xu\|_{L^\infty}\|v\|_{H^{s-1}}+\|v\|_{L^\infty}\|u\|_{H^s}\big).
    \end{align*}
\end{lem}

\begin{dem}
    Here, we use \cite[proposition B.8.1]{lannes2013} with $\sigma(D):=\ds \frac{\textup{id}}{\sqrt{\textup{id}-\mu a\partial_x^2}}$.
    %This operator is a Fourier multiplier of order $0$ uniformly with $\mu$. Indeed, for $f:x\in \R \mapsto \ds\frac{1}{\sqrt{1+x^2}}$, for any $k\in \N$, there exists $C_k>0$ such that for any $x\in \R$, $|f^{(k)}(x)|\les \frac{C_k}{(1+|x|)^k}$. Therefore, for $\mu < \mu_0$, for any $k\in \N$, there exists $\tilde{C}_k>0$ such that for any $\xi \in \R$, we have: $\ds|\partial_\xi^k f(\sqrt{\mu a} \cdot)(\xi)|\les \tilde{C}_k(1+|\xi|^{-k})$. So we can use this generalisation of the Kato-Ponce estimate and conclude.
\qed
\end{dem}

\bigskip
\bigskip
\noindent \Large \textbf{Statements and declarations.}\\
\normalsize

\noindent \textbf{Funding.} The author did not receive specific financial support for this work.\\
\textbf{Competing interests.} The author declares that he has no competing interests.\\
\textbf{Data availability.} Data sharing is not applicable to this article because the study
is purely theoretical.\\
\textbf{About the use of AI.} The author declares that no artificial intelligence was used at any stage of this project.

\bigskip

\small
\bibliographystyle{plain}
\bibliography{Bibliographie}

\begin{thebibliography}{10}

\bibitem{bahouri2011}
Hajer Bahouri, Jean-Yves Chemin, and Rapha{\"e}l Danchin.
\newblock {\em Fourier analysis and nonlinear partial differential equations},
  volume 343 of {\em \textup{Grundlehren Math. Wiss.}}
\newblock Berlin: Springer, 2011.

\bibitem{berestycki1983}
Henri Berestycki and Pierre-Louis Lions.
\newblock \textit{Nonlinear scalar field equations. {I}: {Existence} of a
  ground state}.
\newblock {\em \textup{Arch. Ration. Mech. Anal.}}, 82:313--345, 1983.

\bibitem{boas1954}
Ralph Boas.
\newblock {\em Entire functions}, volume~5 of {\em Pure Appl. Math., Academic
  Press}.
\newblock Academic Press, New York, NY, 1954.

\bibitem{bona2002}
Jerry Bona, Min Chen, and Jean-Claude Saut.
\newblock \textit{Boussinesq equations and other systems for small-amplitude
  long waves in nonlinear dispersive media. {I}: {Derivation} and linear
  theory}.
\newblock {\em \textup{J. Nonlinear Sci.}}, 12(4):283--318, 2002.

\bibitem{bona2005}
Jerry Bona, Thierry Colin, and David Lannes.
\newblock \textit{Long wave approximations for water waves}.
\newblock {\em \textup{Arch. Ration. Mech. Anal.}}, 178(3):373--410, 2005.

\bibitem{bona1997}
Jerry Bona and Yi~Li.
\newblock \textit{Decay and analyticity of solitary waves}.
\newblock {\em \textup{J. Math. Pures Appl. (9)}}, 76(5):377--430, 1997.

\bibitem{bona2009}
Jerry Bona and Nikolay Tzvetkov.
\newblock \textit{Sharp well-posedness results for the {BBM} equation}.
\newblock {\em \textup{Discrete Contin. Dyn. Syst.}}, 23(4):1241--1252, 2009.

\bibitem{boussinesq1877}
Joseph~Valentin Boussinesq.
\newblock \textit{Essai sur la théorie des eaux courantes.}
\newblock M{\'e}m. pr{\'e}s. p. div. sav. de {Paris}. {XXIII}. 666-680 (1877).,
  1877.

\bibitem{brezis1980}
Haïm Brézis and Stephen Wainger.
\newblock \textit{A note on limiting cases of {Sobolev} embeddings and
  convolution inequalities}.
\newblock {\em \textup{Commun. Partial Differ. Equations}}, 5:773--789, 1980.

\bibitem{chen2011}
Min Chen, Nghiem Nguyen, and Shu-Ming Sun.
\newblock \textit{Existence of traveling-wave solutions to {Boussinesq}
  systems}.
\newblock {\em \textup{Differential and Integral Equations}},
  24(9/10):895--908, 2011.

\bibitem{craig1985}
Walter Craig.
\newblock \textit{An existence theory for water waves and the Boussinesq and
  Korteweg-de Vries scaling limits}.
\newblock {\em \textup{Commun. Partial Differ. Equations}}, 10:787--1003, 1985.

\bibitem{ehrström2012}
Mats Ehrnström, Mark Groves, and Erik Wahlén.
\newblock \textit{On the existence and stability of solitary-wave solutions to
  a class of evolution equations of {Whitham} type}.
\newblock {\em \textup{Nonlinearity}}, 25(10):2903--2936, 2012.

\bibitem{ginibre1980}
Jean Ginibre and Giorgio Velo.
\newblock \textit{On a class of non linear {Schr{\"o}dinger} equations with non
  local interactions}.
\newblock {\em \textup{Math. Z.}}, 170:109--136, 1980.

\bibitem{gradshteyn2015}
Izrail Gradshteyn and Iosif Ryzhik.
\newblock {\em Table of integrals, series, and products.}
\newblock Amsterdam: Elsevier/Academic Press, 8th updated and revised ed.
  edition, 2015.

\bibitem{kenig1991}
Carlos Kenig, Gustavo Ponce, and Luis Vega.
\newblock \textit{Oscillatory integrals and regularity of dispersive
  equations}.
\newblock {\em \textup{Indiana Univ. Math. J.}}, 40(1):33--69, 1991.

\bibitem{kenig1993}
Carlos Kenig, Gustavo Ponce, and Luis Vega.
\newblock \textit{Well-posedness and scattering results for the generalized
  {Korteweg}-de {Vries} equation via the contraction principle}.
\newblock {\em \textup{Commun. Pure Appl. Math.}}, 46(4):527--620, 1993.

\bibitem{korteweg1895}
Diederik Korteweg and Gustav de~Vries.
\newblock \textit{On the change of form of long waves advancing in a
  rectangular canal, and on a new type of long stationary waves.}
\newblock {\em \textup{Phil. Mag. (5)}}, 39:422--443, 1895.

\bibitem{lannes2013}
David Lannes.
\newblock \textit{The water waves problem. {Mathematical} analysis and
  asymptotics}.
\newblock {\em \textup{Math. Surv. Monogr.}}, 188, 2013.

\bibitem{linares2015}
Felipe Linares and Gustavo Ponce.
\newblock {\em Introduction to nonlinear dispersive equations}.
\newblock Universitext. New York, NY: Springer, 2nd ed. edition, 2015.

\bibitem{lions1984}
Pierre-Louis Lions.
\newblock \textit{The concentration-compactness principle in the calculus of
  variations. {The} locally compact case, part 1}.
\newblock {\em \textup{Annales de l'Institut Henri Poincaré C, Analyse Non
  Linéaire}}, 1(2):109--145, 1984.

\bibitem{melinand2018}
Benjamin Melinand.
\newblock \textit{Long wave approximation for water waves under a {Coriolis}
  forcing and the {Ostrovsky} equation}.
\newblock {\em \textup{Proc. R. Soc. Edinb., Sect. A, Math.}},
  148(6):1201--1237, 2018.

\bibitem{melinand2024}
Benjamin Melinand.
\newblock \textit{Dispersive estimates for nonhomogeneous radial phases: an
  application to weakly dispersive equations and water wave models}.
\newblock {\em \textup{J. Funct. Anal.}}, 286(1):44, 2024.
\newblock Id/No 110204.

\bibitem{ponce1991}
Gustavo Ponce.
\newblock \textit{On the global well-posedness of the Benjamin-Ono equation.}
\newblock {\em \textup{Differ. Integral Equ.}}, 4(3):527--542, 1991.

\bibitem{schneider2000}
Guido Schneider and C.~Eugene Wayne.
\newblock \textit{The long-wave limit for the water wave problem. {I}: {The}
  case of zero surface tension.}
\newblock {\em \textup{Commun. Pure Appl. Math.}}, 53(12):1475--1535, 2000.

\bibitem{tzvetkov}
Nikolay Tzvetkov.
\newblock \textit{Ill-posedness issues for nonlinear dispersive equations}.
\newblock In {\em \textup{Lectures on nonlinear dispersive equations}}, pages
  63--103. Tokyo: Gakkotosho, 2006.

\end{thebibliography}

\end{document}